\documentclass[11pt]{article}

\usepackage{amsmath,amssymb,amsthm,mathtools}
\usepackage[a4paper,margin=1in]{geometry}
\usepackage[bookmarks,unicode,colorlinks]{hyperref}
\usepackage{xcolor}
\usepackage{graphicx}
\usepackage{microtype}

\numberwithin{equation}{section}

\newtheorem{theorem}{Theorem}[section]
\newtheorem{proposition}[theorem]{Proposition}
\newtheorem{lemma}[theorem]{Lemma}
\newtheorem{assumption}[theorem]{Assumption}
\newtheorem{definition}[theorem]{Definition}
\newtheorem{corollary}[theorem]{Corollary}
\theoremstyle{remark}
\newtheorem{remark}[theorem]{Remark}

\newcommand{\R}{\mathbb R}
\newcommand{\E}{\mathbb E}
\newcommand{\Prob}{\mathbb P}
\newcommand{\dd}{\,\mathrm d}
\newcommand{\Tr}{\operatorname{Tr}}
\newcommand{\divv}{\operatorname{div}}
\newcommand{\Ric}{\operatorname{Ric}}
\newcommand{\cA}{\mathcal A}
\newcommand{\cT}{\mathcal T}
\newcommand{\cS}{\mathcal S}
\newcommand{\norm}[1]{\lVert#1\rVert}
\newcommand{\abs}[1]{\lvert#1\rvert}

\title{
Tube Geometry and Onsager--Machlup Functionals \\
for Degenerate Diffusions with Multiplicative Noise
}

\author{
Qiao Huang,\textsuperscript{1} \quad
Ao Zhang\textsuperscript{2}  \quad and \quad
Johannes Zimmer\textsuperscript{3}\\[0.7em]
\small\textsuperscript{1}School of Mathematics, Southeast University,\\[-0.05em]
\small Nanjing 211189, P.R. China\\[0.2em]
\small \textsuperscript{2}School of Mathematics and Statistics, HNP-LAMA,
Central South University, \\[-0.05em]
\small Changsha 410083, P.R. China\\[0.2em]
\small \textsuperscript{3}School of Computation, Information and Technology,
Technische Universit\"at M\"unchen,\\[-0.05em]
\small Boltzmannstr. 3, 85748 Garching, Germany\\[0.45em]
\small
\href{mailto:qiao.huang@seu.edu.cn}{\texttt{qiao.huang@seu.edu.cn}}\qquad
\href{mailto:aozhang1993@csu.edu.cn}{\texttt{aozhang1993@csu.edu.cn}}
\qquad
\href{mailto:jz@ma.tum.de}{\texttt{jz@ma.tum.de}}
}
\date{}

\begin{document}

\maketitle

\begin{abstract}
We establish Onsager--Machlup formulas for degenerate diffusions with multiplicative noise.
{We decompose the state space into vertical directions, in which the
noise is nondegenerate, and complementary horizontal directions.
The inverse of the vertical diffusion covariance defines a Riemannian
metric that depends on the horizontal component. For tubes of radius
$\varepsilon$ measured in this metric along the horizontal process,
we identify the Onsager--Machlup action and obtain a relative error
of $O(\varepsilon)$ in the small-tube probability for each fixed
smooth admissible reference path. The action contains the vertical
drift-mismatch energy, intrinsic drift
divergence, scalar curvature, and a vertical volume correction
transported by the horizontal motion. The horizontal equation imposes
the admissibility constraint. For coefficients admitting a global
Lamperti transformation, we derive the action for Lamperti-induced
tubes and verify its consistency with an existing additive-noise
formula. The two actions
differ by an explicit trace term arising from their different tube
centers. For Langevin systems with position-dependent matrix noise,
we characterize when the difference between the two actions is a
boundary term and hence preserves minimizers with fixed horizontal
endpoints. We illustrate how the choice of tube can reverse the
ranking of transition paths in a double well and change the preferred
winding number on a cylinder.}
\bigskip\\
\textbf{AMS 2020 Mathematics Subject Classification:} 60H10, 60J60, 58J65.
\\
\textbf{Keywords:}
Onsager--Machlup functional; degenerate diffusion; multiplicative noise;
small-tube asymptotics.
\end{abstract}

\section{Introduction}

The Onsager--Machlup (OM) functional quantifies the relative likelihood
of narrow path tubes around smooth reference trajectories of a
diffusion.  At fixed noise intensity, an OM formula separates the
probability into a common leading small-ball factor and a finite
path-dependent exponential weight.  The negative logarithm of this
weight is the OM action, up to a path-independent additive constant.
It supports likelihood comparisons and variational descriptions of
most probable paths for a specified tube geometry.  The subject
originated in the analysis of Gaussian fluctuations in irreversible
thermodynamics by Onsager and Machlup
\cite{MachlupOnsager1953,OnsagerMachlup1953}, whose second paper also
treated systems with kinetic energy.  Stratonovich
\cite{Stratonovich1971} developed probabilistic formulations using
tubes around reference curves, and D\"urr and Bach
\cite{DurrBach1978} gave a measure-theoretic derivation for constant
diffusion matrices.

We study the following triangular system with multiplicative
noise, starting from a fixed point $(x_0,y_0)\in\R^d\times\R^m$:
\begin{equation}\label{eq:intro-system}
\left\{
 \begin{aligned}
 \dd X_t&=v(X_t,Y_t)\,\dd t,\\
 \dd Y_t&=b(X_t,Y_t)\,\dd t+\sigma(X_t,Y_t)\,\dd W_t,
 \qquad 0\leq t\leq T,
 \end{aligned}
 \right.
\end{equation}
where $W$ is an $m$-dimensional Brownian motion.
We call $X_t\in\R^d$ the \emph{horizontal component} and
$Y_t\in\R^m$ the \emph{vertical component}.  In kinetic models, for
example, $X$ is position and $Y$ is velocity.  Under
Assumption~\ref{ass:smooth}, the coefficients are smooth, the vertical
covariance $a=\sigma\sigma^\top$ is positive definite at every point,
and the solution is non-explosive on $[0,T]$.  

A smooth reference path
$(\phi,\psi)\colon[0,T]\to\R^d\times\R^m$ is \emph{admissible} if it
starts at $(x_0,y_0)$ and satisfies $\dot\phi_t=v(\phi_t,\psi_t)$.
For each horizontal position $x$, the inverse covariance $g=a^{-1}$
defines a Riemannian metric $g(x,\cdot)$ on the vertical space $\R^m$.
The key question is how the dependence of this metric on the random
position $X_t$ affects the probability of staying close to $\psi$.

Our first result (Theorem~\ref{thm:main}) gives the current-metric
tube asymptotic
\[
\Prob\bigg(\sup_{0\leq t\leq T}
 d_{X_t}(Y_t,\psi_t)<\varepsilon\bigg)
 \sim p_m(\varepsilon)\exp\big\{-\cS[\phi,\psi]\big\},
 \qquad \varepsilon\downarrow0,
\]
where $d_x$ is the distance induced by $g(x,\cdot)$,
$p_m(\varepsilon)$ is the Brownian small-ball probability
\eqref{eq:Brownian-small-ball-probability}, and the action is
\begin{equation}\label{eq:intro-action}
 \cS[\phi,\psi]=\int_0^T\Bigl[
 \frac12|\dot\psi_t-\mathfrak b|_g^2
     +\frac12\divv_V\mathfrak b+\frac12v\cdot\nabla_x\log\rho
     -\frac1{12}R_V\Bigr]\,\dd t.
\end{equation}
All coefficient fields in \eqref{eq:intro-action} are
defined in Section~\ref{sec:model} and evaluated at $(\phi_t,\psi_t)$.
Here $\rho=\sqrt{\det g}$ is the vertical volume density,
$\mathfrak b$ is the intrinsic vertical drift
\eqref{eq:intrinsic-vertical-drift}, and $\divv_V$ and $R_V$ denote
the divergence and scalar curvature of $g(\phi_t,\cdot)$, as defined
in \eqref{eq:vertical-divergence} and \eqref{eq:RV}, respectively.
Alongside the vertical energy,
drift divergence, and scalar curvature, the term
$\frac12v\cdot\nabla_x\log\rho$ measures the change of vertical volume
under horizontal transport.  It identifies how the degenerate
component contributes geometrically to the vertical small-tube
probability.  The horizontal equation also fixes admissibility;
there is no additional horizontal energy or full-space divergence term.

{Suppose now that a smooth global Lamperti map $\Sigma$
satisfies $\nabla_y\Sigma=\sigma^{-1}$ 
as in Assumption~\ref{ass:Lamperti-compatible}.
In the transformed system the vertical diffusion matrix is the
identity. Applying Theorem~\ref{thm:main} to this system yields
Theorem~\ref{thm:Lamperti-OM} for the Lamperti-induced tube:}
\[
 {\Prob\bigg(\sup_{t\leq T}
   |\Sigma(X_t,Y_t)-\Sigma(\phi_t,\psi_t)|<\varepsilon\bigg)
   \sim p_m(\varepsilon)\exp\big\{-\cS^\Sigma[\phi,\psi]\big\},
   \qquad \varepsilon\downarrow0,}
\]
where
\[
 \cS^\Sigma[\phi,\psi]
 =\cS[\phi,\psi]
  +\frac12\int_0^T
    \Tr(\nabla_x\Sigma\,\nabla_yv\,\sigma)(\phi_t,\psi_t)\,\dd t.
\]
The trace term comes from the choice of center in
Lamperti coordinates.  Both tubes constrain $\Sigma(X_t,Y_t)$, but
the current-metric tube is centered at $\Sigma(X_t,\psi_t)$, whereas
the Lamperti-induced tube is centered at $\Sigma(\phi_t,\psi_t)$.
{Only the first center can depend on the random horizontal
motion. For each fixed admissible path, both probability formulas
have relative error $O_{\phi,\psi}(\varepsilon)$.
Corollary~\ref{cor:Lamperti-tube-ratio} shows that the log probability
ratio (Lamperti-induced over current-metric) equals the negative of
the trace correction above up to $O_{\phi,\psi}(\varepsilon)$.}

When does this distinction affect the most probable
transition path? For Langevin systems on $\R^m$ with $\dot\phi=\psi$,
position-dependent noise $\sigma(x)$ and $\Sigma(x,y)=\sigma(x)^{-1}y$,
Proposition~\ref{prop:position-noise-endpoint} shows that the action
difference depends only on the horizontal endpoints if and only if
the one-form $h_\sigma(x)\cdot\dd x$ defined by
\eqref{eq:position-noise-field} is closed.
In that case the two actions have the same minimizers for fixed
horizontal endpoints. {In a double well, the two actions
can reverse the ranking of the upper and lower stationary branches
(Section~\ref{subsec:double-well-channels}). On a cylinder, a closed
one-form need not be exact: its integral can distinguish winding
classes without changing the Euler--Lagrange equation
(Section~\ref{subsec:winding-cylinder}).}

\paragraph{Relation to previous work.}
The geometric OM formula for elliptic diffusions
identifies the energy, divergence and curvature terms in
\eqref{eq:intro-action}; see Takahashi and Watanabe
\cite{TakahashiWatanabe1981} and Fujita and Kotani
\cite{FujitaKotani1982}.  Hara and Takahashi
\cite{HaraTakahashi1996,HaraTakahashi2016} gave probabilistic
interpretations of the curvature term.  Our proof uses the normal
coordinates and martingale estimates of Capitaine \cite{Capitaine2000}.
For time-dependent elliptic diffusions, Coulibaly-Pasquier
\cite{Coulibaly2014} obtained a volume correction.  We recover it
when $X_t=t$.  In \eqref{eq:intro-system}, however, the metric can
depend on the noise through $X_t$, so a formula for a prescribed
time-dependent metric does not apply directly.

For degenerate systems with additive noise,
Aihara and Bagchi \cite{AiharaBagchi1999} derived an OM formula in
state estimation, and Liu and Gao \cite{LiuGao2024} treated triangular
systems for a class of norms. {After the Lamperti
transformation \cite{Lamperti1964}, our action agrees with the
additive-noise formula of Aihara and Bagchi, which gives an $o(1)$
remainder in the exponent (Remark~\ref{rem:Lamperti-independent}).
The quantitative estimate follows from Theorem~\ref{thm:main},
which also applies when no global Lamperti map exists, in
particular for non-flat vertical metrics.}

The regularity of reference paths and the choice of
tube norm were studied by Zeitouni \cite{Zeitouni1989} and Capitaine
\cite{Capitaine1995}, respectively.  Shepp and Zeitouni
\cite{SheppZeitouni1992} established conditional exponential estimates
for Wiener integrals with deterministic integrands.  Here the
integrands depend on both components of the reference process.
Other extensions concern jump diffusions \cite{ChaoDuan2019} and
infinite-dimensional systems
\cite{BardinaRoviraTindel2003,MayerWolfZeitouni1993}.
Huang, Huang, and Duan \cite{HuangHuangDuan2024} characterized most
probable transition paths using Markovian bridges.  In our
variational comparisons the endpoint constraints are imposed on
the reference paths, not on the sampled diffusion in the OM formulas.

After obtaining our results, we became aware of the
preprint by Wu, Chao, and Duan
\cite[Theorem~3.2, equations~(3.5)--(3.6)]{WuChaoDuan2026},
who derive an OM action for degenerate systems with multiplicative
noise using a Lamperti-type transformation.
{For time-independent coefficients, under the common
hypotheses and with the same Lamperti map, their action agrees with
$\cS^\Sigma$ in Theorem~\ref{thm:Lamperti-OM}. This agreement concerns
the action formula and does not identify the underlying tube events.}
The current-metric formula of Theorem~\ref{thm:main}, which does not
require Lamperti coordinates and includes non-flat vertical metrics,
is not covered by that work.  The comparison between the two tube
geometries is also not addressed there.

\paragraph{Main difficulties and proof strategy.}
The singular covariance prevents an elliptic geometric construction
on the entire state space.  We retain the horizontal ODE and perform
that construction in the vertical space, where the covariance is
nondegenerate.

The vertical metric is evaluated at the random horizontal component
$X_t$.  Uniform equivalence with a metric frozen at $\phi_t$ does not
suffice to compare finite logarithmic corrections when the leading
logarithms have order $\varepsilon^{-2}$.  We therefore
construct moving normal coordinates for $g(X_t,\cdot)$.
{The Gauss lemma} gives an exact local
distance identity, while the horizontal ODE and Gronwall's inequality
show that a small vertical coordinate keeps $X$ within
$O(\varepsilon)$ of $\phi$.  These facts prove an exact
correspondence between the intrinsic tube and a Euclidean small-ball
event after localization.  The horizontal component remains part of
the joint system throughout.

We then estimate a Girsanov density conditioned on an exponentially
rare small-ball event.  Unconditional smallness of a stochastic
integral does not suffice.  A joint Hara reference system keeps the
same diffusion coefficient and horizontal equation while changing
the vertical drift. {Its squared radius, stopped at the tube
boundary, has the law of a squared Bessel process stopped at the
corresponding level. This gives the Brownian small-ball factor.}
A conditional one-form estimate uses
orthogonality of angular and radial martingales to preserve the
radial survival probability under an auxiliary change of measure.
The bounded horizontal velocity in the localized system controls the
additional time integrals.  The conditional estimate reduces the
path-dependent exponent to a deterministic center value with an
$O(\varepsilon)$ error, and normal-coordinate expansions identify
its geometric terms.  Comparison with the equation frozen along
$\phi$ follows as a corollary.  We work with smooth coefficients and
reference paths to focus on these mechanisms.

\paragraph{Organization of the paper.}
{Section~\ref{sec:model} states the two OM formulas
and gives a quantitative comparison of the tube probabilities.}
{Section~\ref{sec:examples} recovers several classical
cases, derives an endpoint criterion for Langevin systems, and
examines channel selection in a double well and winding selection on
a cylinder.}
Section~\ref{sec:euclidean-reduction} constructs moving normal
coordinates and proves the exact reduction to a Euclidean tube.
Section~\ref{sec:small-ball} states the conditional Hara estimate
and proves the small-ball expansion for the transformed joint system.
Section~\ref{sec:proof-current-metric} identifies the center weight
geometrically and completes the proof of the current-metric theorem.
{Section~\ref{sec:Lamperti-comparison} derives the
Lamperti-induced formula from the current-metric theorem and
compares the resulting action with the additive-noise formula
of Aihara and Bagchi.}
Appendix~\ref{app:auxiliary-proofs} collects the auxiliary proofs.

\paragraph{Notation.}
We write $\abs{\cdot}$ for the Euclidean norm and $\cdot$ for the
Euclidean inner product.  The transpose and trace of a matrix are
denoted by $A^{\top}$ and $\Tr A$.  Vector and matrix components are
usually indexed by $i,j,k,l,\ldots$.  For a matrix viewed as a linear
map, $A^i_j$ denotes the entry in row $i$ and column $j$; column vectors
have components $u^i$, and covectors have components $\alpha_i$.
Metric and other tensor components retain their covariant or
contravariant index positions.  A repeated coordinate index is summed
over its indicated range only when it occurs once as an upper index
and once as a lower index.

The operators $\nabla_x$, $\divv_x$, and $\Delta_x$ denote the Euclidean
gradient, divergence, and Laplacian with respect to the $x$-coordinates.
The corresponding operators in the $y$- or $z$-coordinates are obtained
by replacing the subscript $x$ with $y$ or $z$.
For a vector-valued map, $\nabla_x$ denotes its Jacobian, with output
components indexing rows and differentiated coordinates indexing
columns; higher derivatives are interpreted as multilinear maps.
For continuous semimartingales, $[M,N]$ denotes quadratic covariation,
and $[M]:=[M,M]$ denotes quadratic variation.

The time horizon $T>0$ is fixed.  For a bounded path $\omega$, let
\[
 \norm{\omega}_t:=\sup_{0\leq s\leq t}\abs{\omega_s},
 \qquad 0\leq t\leq T.
\]
A random endpoint, such as $t\wedge\tau$, is interpreted pathwise.
In path arguments, $\cdot$ denotes running time.  The space
$C_0([0,T];\R^k)$ consists of continuous paths starting at zero and
is equipped with $\norm{\cdot}_T$.
Finally, $O(1)$ denotes a quantity bounded as $\varepsilon\downarrow0$,
$o(1)$ denotes a quantity tending to zero, and
$r_\varepsilon=O_{\phi,\psi}(\varepsilon)$ means
$|r_\varepsilon|\leq C_{\phi,\psi}\varepsilon$ for all sufficiently
small $\varepsilon>0$, with a constant independent of $\varepsilon$.

\section{Setting and main results}
\label{sec:model}

Fix $d,m\in\mathbb N$.  Let
$(\Omega,\mathcal F,(\mathcal F_t)_{0\leq t\leq T},\Prob)$ be a filtered
probability space satisfying the usual conditions, and let $W$ be an
$m$-dimensional $(\mathcal F_t)$-Brownian motion.
The deterministic coefficient fields are
\[
\begin{aligned}
 v&\colon\R^d\times\R^m\longrightarrow\R^d,&
 b&\colon\R^d\times\R^m\longrightarrow\R^m,\\
 \sigma&\colon\R^d\times\R^m
 \longrightarrow\R^{m\times m}.
\end{aligned}
\]
Starting from the deterministic point
$(x_0,y_0)\in\R^{d+m}$, we consider the time-homogeneous triangular
degenerate system
\begin{equation}\label{eq:model}
\left\{
\begin{aligned}
 \dd X_t&=v(X_t,Y_t)\,\dd t,\\
 \dd Y_t&=b(X_t,Y_t)\,\dd t+\sigma(X_t,Y_t)\,\dd W_t,
 \qquad 0\leq t\leq T.
\end{aligned}
\right.
\end{equation}
We call $\R^d$ the \emph{horizontal space} and $\R^m$ the
\emph{vertical space}.  The process $X_t\in\R^d$ is the
\emph{horizontal component}, also called the \emph{current component},
and $Y_t\in\R^m$ is the \emph{vertical component}.  The term
\emph{current} emphasizes evaluation at the actual horizontal state
$X_t$, as opposed to a prescribed reference path.
Put
\[
 a(x,y):=\sigma(x,y)\sigma(x,y)^{\top}.
\]

Throughout the paper we impose the following standing regularity
hypothesis.

\begin{assumption}\label{ass:smooth}
The coefficient fields satisfy
\[
 v,b,\sigma\in C^\infty.
\]
The matrix $a(x,y)$ is positive definite at every $(x,y)\in\R^{d+m}$, and the maximal
strong solution of \eqref{eq:model} starting from $(x_0,y_0)$ is non-explosive
on $[0,T]$.
\end{assumption}

Smoothness gives local Lipschitz continuity and hence a unique maximal
strong solution. 
Let
\[
 \mathcal C_{(x_0,y_0)}
 :=\left\{
 (\phi,\psi)\in C^\infty([0,T];\R^{d+m}):
 (\phi_0,\psi_0)=(x_0,y_0)
 \right\}
\]
be the space of deterministic smooth reference paths with the prescribed
initial point; here smoothness on $[0,T]$ means smooth extendability to an
open interval containing $[0,T]$.

\begin{definition}[Admissible path]
The path $(\phi,\psi)\in\mathcal C_{(x_0,y_0)}$ is \emph{admissible} if
\begin{equation}\label{eq:admissibility}
 \dot\phi_t=v(\phi_t,\psi_t),
 \qquad 0\leq t\leq T.
\end{equation}
The collection of admissible paths is denoted by $\cA$.
\end{definition}

For a fixed smooth vertical path $\psi$ and initial value $x_0$, the ordinary
differential equation \eqref{eq:admissibility} has at most one solution
$\phi$ by local uniqueness.  Thus, within $\cA$, the vertical path
determines the admissible horizontal path whenever that path exists on $[0,T]$.

The Brownian small-ball factor used in both results is
\begin{equation}\label{eq:Brownian-small-ball-probability}
 p_m(\varepsilon):=\Prob(\norm{W}_T<\varepsilon),
 \qquad \varepsilon>0.
\end{equation}
We study two tube geometries for the same admissible reference paths.
The first uses the vertical distance evaluated at the horizontal
component.  The second uses
a global Lamperti coordinate, under an additional compatibility
assumption on the diffusion coefficient.

{Positive definiteness of $a$ makes the second-order part
of the generator pointwise elliptic in the vertical variables.}
Set
\[
 g(x,y):=a(x,y)^{-1}.
\]
For each $x\in\R^d$, $g(x,\cdot)$ defines an $x$-dependent
Riemannian metric on the vertical space $\R^m$. 
No metric is imposed on the horizontal space, and the
diffusion remains degenerate on $\R^{d+m}$.
We write $g_{ij}$ for the entries of $g$,
and $a^{ij}$ for the entries of $a$.
Following the usual geometric convention, we also write
$(g^{ij}):=(g_{ij})^{-1}$; thus $g^{ij}=a^{ij}$, and we use these
two notations interchangeably below.
For $u,w\in T_y\R^m\simeq\R^m$, the Riemannian inner product and
the induced norm are given by
\[
 \langle u,w\rangle_{g(x,y)}:=u^{\top}g(x,y)w,
 \qquad
 \abs{u}_{g(x,y)}:=\langle u,u\rangle_{g(x,y)}^{1/2}.
\]
Let $d_x$ be the corresponding Riemannian distance on the vertical
space. For each fixed $x$, the Riemannian volume density of
$g(x,\cdot)$ in the vertical coordinates $y$ is
\[
\rho(x,y):=\sqrt{\det g(x,y)},
\]
so the volume element is $\rho(x,y)\dd y$.

Both actions use the intrinsic vertical
drift and the vertical divergence associated with the family of metrics $g(x,\cdot)$. 
The intrinsic vertical drift with respect to the metric $g$ is given in coordinates by
\begin{equation}\label{eq:intrinsic-vertical-drift}
 \mathfrak b^j
 :=b^j-\frac{1}{2\rho}
   \partial_{y^i}(\rho g^{ij}).
\end{equation}
For a vertical
vector field $u=u^i\partial_{y^i}$, define its divergence with respect to $g$ by
\begin{equation}\label{eq:vertical-divergence}
 \divv_V u:=\rho^{-1}\divv_y(\rho u)
 =\divv_yu+u\cdot\nabla_y\log\rho.
\end{equation}

\subsection{The current-metric Onsager--Machlup formula}
\label{subsec:current-fiber-result}

For fixed $x$, the Christoffel symbols $\Gamma^k_{ij}$
and the Laplace--Beltrami operator $\Delta_V$ of the vertical space
$(\R^m,g(x,\cdot))$ are
\begin{equation}\label{eq:vertical-Laplacian}
 \Gamma^k_{ij}
 =\frac12g^{kl}
   \bigl(\partial_{y^i}g_{jl}
        +\partial_{y^j}g_{il}
        -\partial_{y^l}g_{ij}\bigr),
 \qquad
 \Delta_V
 =g^{ij}
  \bigl(\partial_{y^i}\partial_{y^j}
       -\Gamma^k_{ij}\partial_{y^k}\bigr).
\end{equation}
With $\Ric_{ij}$ denoting the components of the vertical
Ricci tensor, our sign convention for the scalar curvature $R_V$ is
\begin{equation}
\label{eq:RV}
 R_V
 =g^{ij}\Ric_{ij}
  =g^{ij}\bigl(
    \partial_{y^k}\Gamma^k_{ij}
   -\partial_{y^j}\Gamma^k_{ik}
   +\Gamma^k_{ij}\Gamma^l_{kl}
   -\Gamma^k_{il}\Gamma^l_{jk}\bigr).
\end{equation}
For $f\in C_c^\infty(\R^{d+m})$, the infinitesimal generator of
\eqref{eq:model} is
\begin{equation}\label{eq:generator-coordinate}
 \mathcal Lf
 =v\cdot\nabla_xf+b\cdot\nabla_yf
  +\frac12a^{ij}\partial_{y^i}\partial_{y^j}f.
\end{equation}
Since
\(
 g^{ij}\Gamma^k_{ij}
 =-\rho^{-1}\partial_{y^i}(\rho g^{ik}),
\)
the intrinsic drift defined in \eqref{eq:intrinsic-vertical-drift} satisfies
\begin{equation}\label{eq:intrinsic-drift-Christoffel}
 \mathfrak b^k=b^k+\frac12g^{ij}\Gamma^k_{ij}.
\end{equation}
Consequently, the generator can equivalently be written as
\begin{equation}\label{eq:generator-geometric}
 \mathcal L
 =v\cdot\nabla_x+\mathfrak b\cdot\nabla_y+\frac12\Delta_V,
\end{equation}
where the vertical part is expressed in terms of the
metric $g(x,\cdot)$ and the intrinsic drift.  Thus $\mathfrak b(x,\cdot)$, rather than the
It\^o drift $b(x,\cdot)$ alone, is the geometric vertical drift in the
fixed product coordinates.

For $(\phi,\psi)\in\cA$, define the \emph{current-metric tube} using
the vertical metric $g(X_t,\cdot)$ evaluated at the current
component:
\begin{equation}\label{eq:current-tube}
\cT_\varepsilon(\psi)
 =\left\{
   \norm{d_{X_\cdot}(Y_\cdot,\psi_\cdot)}_T<\varepsilon
  \right\}.
\end{equation}
The joint upper semicontinuity of $(x,y_1,y_2)\mapsto d_x(y_1,y_2)$
and compactness of $[0,T]$ make the tube functional in
\eqref{eq:current-tube} upper semicontinuous in the uniform path topology,
so $\cT_\varepsilon(\psi)\in\mathcal F_T$.

In the fixed product coordinates $(x,y)$, define the Lagrangian
$L{\colon}\R^d\times\R^m\times\R^m\to\R$ by
\begin{equation}\label{eq:coordinate-Lagrangian}
\begin{aligned}
 L(x,y;u):={}&\frac12\abs{u-\mathfrak b(x,y)}_{g(x,y)}^2
   +\frac12\divv_V\mathfrak b(x,y)\\
 &+\frac12v(x,y)\cdot\nabla_x\log\rho(x,y)
   -\frac1{12}R_V(x,y).
\end{aligned}
\end{equation}
Here $\mathfrak b$ is given by \eqref{eq:intrinsic-drift-Christoffel}
and $R_V$ by \eqref{eq:RV}.
The volume term in \eqref{eq:coordinate-Lagrangian} measures the change
in the logarithmic vertical volume density due to horizontal motion alone. Indeed,
by admissibility,
\[
 \frac12(v\cdot\nabla_x\log\rho)(\phi_t,\psi_t)
 =\left.\frac12\frac{\dd}{\dd s}\log\rho(\phi_s,\psi_t)\right|_{s=t}
 =\frac12\dot\phi_t\cdot\nabla_x\log\rho(\phi_t,\psi_t).
\]
The vertical coordinate $\psi_t$ is held fixed in this
derivative, just as in the time-dependent volume term of
\cite[Theorem~1, p.~106]{Coulibaly2014}.

Define
$\cS\colon\mathcal C_{(x_0,y_0)}\to\R\cup\{+\infty\}$ by setting, for
$(\phi,\psi)\in\cA$,
\begin{equation}\label{eq:action-functional}
 \cS[\phi,\psi]
 :=\int_0^T L(\phi_t,\psi_t;\dot\psi_t)\,\dd t;
\end{equation}
for
$(\phi,\psi)\in\mathcal C_{(x_0,y_0)}\setminus\cA$, set
$\cS[\phi,\psi]=+\infty$.  This extension is a convention for constrained
variational problems: the tube asymptotic below is asserted only on $\cA$.
It is not a probabilistic conclusion for a non-admissible reference path.
Indeed, the event \eqref{eq:current-tube} uses the reference path only through
its vertical component $\psi$, so changing $\phi$ while keeping $\psi$ fixed does not
change that event.
Our first main result gives the small-tube asymptotic for this geometry.

\begin{theorem}[Degenerate Onsager--Machlup formula]\label{thm:main}
Under Assumption~\ref{ass:smooth}, for every
$(\phi,\psi)\in\cA$, the small-tube probability satisfies
\begin{equation}\label{eq:main-asymptotic}
 \Prob\bigl(\cT_\varepsilon(\psi)\bigr)
 =p_m(\varepsilon)\exp\{-\cS[\phi,\psi]\}
   [1+O_{\phi,\psi}(\varepsilon)],
 \qquad \varepsilon\downarrow0.
\end{equation}
For each fixed $(\phi,\psi)\in\cA$, the relative error
in \eqref{eq:main-asymptotic} is deterministic and bounded in absolute
value by $C_{\phi,\psi}\varepsilon$ for all sufficiently small
$\varepsilon>0$.
The Brownian factor $p_m(\varepsilon)$ is defined in
\eqref{eq:Brownian-small-ball-probability} and is independent of the
reference path.
\end{theorem}

The proof is given in Section~\ref{sec:proof-current-metric}, using the
reductions in Sections~\ref{sec:euclidean-reduction} and~\ref{sec:small-ball}.

\begin{remark}[Time-dependent coefficients]\label{rem:time-dependent-OM}
Theorem~\ref{thm:main} extends to system \eqref{eq:model} with coefficients
$v(t,x,y)$, $b(t,x,y)$ and $\sigma(t,x,y)$ that are jointly smooth on
an open time interval containing $[0,T]$.  Assume that
$a=\sigma\sigma^{\top}$ remains positive definite and that the solution
is non-explosive on $[0,T]$.  Set $g(t,x,y)=a(t,x,y)^{-1}$ and
$\rho(t,x,y)=\sqrt{\det g(t,x,y)}$, and define the vertical geometric
quantities at each fixed $(t,x)$ as before.  Admissibility becomes
$\dot\phi_t=v(t,\phi_t,\psi_t)$, and the current-metric tube $\cT_\varepsilon(\psi)$ uses the
distance $d_{t,X_t}(Y_t,\psi_t)$.
Then the time-dependent Lagrangian is
\begin{equation}\label{eq:time-dependent-Lagrangian}
\begin{aligned}
 L(t,x,y;u)
 ={}&\frac12\abs{u-\mathfrak b(t,x,y)}_{g(t,x,y)}^2
     +\frac12\divv_V\mathfrak b(t,x,y)\\
 &+\frac12\bigl(\partial_t+v(t,x,y)\cdot\nabla_x\bigr)
       \log\rho(t,x,y)
   -\frac1{12}R_V(t,x,y){,}
\end{aligned}
\end{equation}
and the corresponding action is
\[
 \cS[\phi,\psi]=\int_0^T L(t,\phi_t,\psi_t;\dot\psi_t)\,\dd t.
\]
Indeed, adjoining the deterministic clock gives the autonomous
horizontal state $\widehat X_t=(t,X_t)$ with drift
$\widehat v(s,x,y)=(1,v(s,x,y))$ and reference path $(t,\phi_t)$.
To extend the coefficients to all clock values without
losing positive definiteness, compose their time argument with a smooth
map from $\R$ into the given interval that equals the identity on
$[0,T]$. Theorem~\ref{thm:main} then applies to the augmented system.
Since the clock has unit speed, the horizontal derivative in
\eqref{eq:coordinate-Lagrangian} becomes
\[
 \widehat v\cdot\nabla_{(s,x)}\log\rho
 =\partial_s\log\rho+v\cdot\nabla_x\log\rho,
\]
which gives the additional term
$\frac12\partial_t\log\rho$ in \eqref{eq:time-dependent-Lagrangian}.
\end{remark}

\begin{remark}[Current-metric versus reference-metric tubes]
{Replacing $d_{X_t}$ by $d_{\phi_t}$ in
\eqref{eq:current-tube} may change the event. The two distances
coincide if $g$ is independent of $x$ or if $X_t=\phi_t$ for all $t$.
In general, uniform equivalence of the distances on the localized
neighborhood does not determine the $O(1)$ term in the logarithm of
the tube probability, whose leading term is of order $\varepsilon^{-2}$.
We do not assert a general asymptotic for the reference-metric tube.}
\end{remark}

\subsection{The Lamperti-induced Onsager--Machlup formula}

Our second main result concerns a special coefficient class in which
a global change of vertical coordinates makes the noise additive.
Its tube is defined using those coordinates and need not coincide
with the current-metric tube of Theorem~\ref{thm:main}.

\begin{assumption}[Smooth Lamperti-compatible subclass]
\label{ass:Lamperti-compatible}
In addition to Assumption~\ref{ass:smooth}, suppose that there are
$y_*\in\R^m$ and a smooth map
$\Sigma{\colon}\R^{d+m}\to\R^m$ such that
\begin{equation}\label{eq:Lamperti-Jacobian-normalization}
 \nabla_y\Sigma(x,y)=\sigma(x,y)^{-1},
 \qquad \Sigma(x,y_*)=0,
\end{equation}
and $(x,y)\mapsto(x,\Sigma(x,y))$ is a global smooth diffeomorphism of
$\R^{d+m}$.
\end{assumption}
The first condition in
\eqref{eq:Lamperti-Jacobian-normalization} determines $\Sigma$ only up
to an $x$-dependent translation. The second condition,
$\Sigma(x,y_*)=0$ for every $x$, removes this freedom by choosing the
same vertical base point in every fiber. This point need not be $y_0$.

Equality of
mixed derivatives in \eqref{eq:Lamperti-Jacobian-normalization} gives the
compatibility condition
\begin{equation}\label{eq:Lamperti-compatibility}
 \partial_{y^k}(\sigma^{-1})^i_j
 =\partial_{y^j}(\sigma^{-1})^i_k,
 \qquad 1\leq i,j,k\leq m.
\end{equation}
Thus every row of $\sigma^{-1}$ is a closed one-form in the vertical
variables. For each fixed $x$, this is the compatibility condition in
\cite[Proposition~1, equation~(10), p.~910]{AitSahalia2008}.
This condition gives local Lamperti coordinates; global invertibility
is a separate requirement in Assumption~\ref{ass:Lamperti-compatible}.

Define the transformed coefficient fields $\alpha,\beta$ by
\begin{equation}\label{eq:Lamperti-coefficients}
\begin{aligned}
 \alpha(x,\Sigma(x,y))&=v(x,y),\\
\beta(x,\Sigma(x,y))&=\nabla_x\Sigma(x,y)v(x,y)+\sigma(x,y)^{-1}\mathfrak b(x,y).
\end{aligned}
\end{equation}
{By Lemma~\ref{Lamperti-red}, the process
$U_t=\Sigma(X_t,Y_t)$ satisfies}
\[
 {\dd X_t=\alpha(X_t,U_t)\,\dd t,\qquad
 \dd U_t=\beta(X_t,U_t)\,\dd t+\dd W_t.}
\]
{The current-metric tube for this transformed system
is therefore a Euclidean tube in $U$. Its expression in the original
variables motivates the following definition.}

For $(\phi,\psi)\in\cA$, define the
\emph{Lamperti-induced tube} by
\begin{equation}\label{eq:Lamperti-tube}
 \cT_\varepsilon^\Sigma(\phi,\psi)
 :=\left\{\norm{\Sigma(X_\cdot,Y_\cdot)-\Sigma(\phi_\cdot,\psi_\cdot)}_T<\varepsilon\right\}.
\end{equation}

\begin{theorem}[OM functional for the Lamperti-induced tube]
\label{thm:Lamperti-OM}
{Under Assumption~\ref{ass:Lamperti-compatible},
for every fixed $(\phi,\psi)\in\cA$,}
\begin{equation}\label{eq:Lamperti-OM-asymptotic}
 {\Prob(\cT_\varepsilon^\Sigma(\phi,\psi))
 =p_m(\varepsilon)\exp\{-\cS^\Sigma[\phi,\psi]\}
 [1+O_{\phi,\psi}(\varepsilon)],
 \qquad \varepsilon\downarrow0,}
\end{equation}
where
\begin{equation}\label{eq:Lamperti-action}
\begin{aligned}
 \cS^\Sigma[\phi,\psi]
 =\frac12\int_0^T\Bigl[
 &|\dot\psi_t-\mathfrak b(\phi_t,\psi_t)|_{g(\phi_t,\psi_t)}^2\\
&+\bigl(\divv_V\mathfrak b+v\cdot\nabla_x\log\rho+\Tr(\nabla_x\Sigma\,\nabla_yv\,\sigma)\bigr)(\phi_t,\psi_t)\Bigr]\,\dd t.
\end{aligned}
\end{equation}
{The relative error is deterministic, with the same
meaning as in Theorem~\ref{thm:main} for the fixed map $\Sigma$.}
As for $\cS$, we set $\cS^\Sigma[\phi,\psi]=+\infty$
for $(\phi,\psi)\in\mathcal C_{(x_0,y_0)}\setminus\cA$ as a variational
convention. The probability
formula \eqref{eq:Lamperti-OM-asymptotic} applies only to admissible paths.
\end{theorem}

{Section~\ref{sec:Lamperti-comparison} proves
Theorem~\ref{thm:Lamperti-OM} by applying Theorem~\ref{thm:main}
in Lamperti coordinates. No global bounds on the transformed
drifts or their derivatives are needed. The Lamperti reduction
and divergence identity alone require only $v,b\in C^2$ and
$\sigma,\Sigma\in C^3$; we retain smooth coefficients and paths
for the probability estimates.}

\subsection{Why the two actions differ}
Under Assumption~\ref{ass:Lamperti-compatible},
\begin{equation}\label{eq:Lamperti-flat-geometry}
 (\nabla_y\Sigma(x,y))^{\top}\nabla_y\Sigma(x,y)
   =\sigma(x,y)^{-\top}\sigma(x,y)^{-1} = g(x,y).
\end{equation}
For each fixed $x$, the map $y\mapsto\Sigma(x,y)$
from $(\R^m,g(x,\cdot))$ to the Euclidean space $\R^m$ therefore
preserves curve lengths.  Since it is a global
diffeomorphism, taking the infimum over all joining curves gives
\[
 d_x(y_1,y_2)=|\Sigma(x,y_1)-\Sigma(x,y_2)|.
\]
Consequently, the current-metric tube of Theorem~\ref{thm:main} is
\begin{equation}\label{eq:Lamperti-current-tube}
 \cT_\varepsilon(\psi)
 =\left\{\norm{\Sigma(X_\cdot,Y_\cdot)-\Sigma(X_\cdot,\psi_\cdot)}_T<\varepsilon\right\},
\end{equation}
whereas the Lamperti-induced tube in
\eqref{eq:Lamperti-tube} is
\[
 \cT_\varepsilon^\Sigma(\phi,\psi)
 =\left\{\norm{\Sigma(X_\cdot,Y_\cdot)-\Sigma(\phi_\cdot,\psi_\cdot)}_T
 <\varepsilon\right\}.
\]
{Both events constrain $\Sigma(X_t,Y_t)$. Their centers
$\Sigma(X_t,\psi_t)$ and $\Sigma(\phi_t,\psi_t)$ can differ when
$X_t\ne\phi_t$. By contrast, the reference-metric tube uses}
\[
 {d_{\phi_t}(Y_t,\psi_t)
 =|\Sigma(\phi_t,Y_t)-\Sigma(\phi_t,\psi_t)|.}
\]
{It freezes the horizontal argument in both terms, not
just in the center as in \eqref{eq:Lamperti-tube}.}
The global isometry also preserves curvature, so the vertical metric
is flat and $R_V=0$. {For $(\phi,\psi)\in\cA$,
comparing \eqref{eq:coordinate-Lagrangian} and
\eqref{eq:Lamperti-action} gives}
\begin{equation}\label{eq:Lamperti-action-difference}
 \cS^\Sigma[\phi,\psi]-\cS[\phi,\psi]
 =\frac12\int_0^T
   \Tr((\nabla_x\Sigma)\,(\nabla_yv)\,\sigma)(\phi_t,\psi_t)\,\dd t.
\end{equation}

\begin{corollary}[{Quantitative comparison of the two tube probabilities}]
\label{cor:Lamperti-tube-ratio}
{Under Assumption~\ref{ass:Lamperti-compatible}, for
each fixed $(\phi,\psi)\in\cA$,}
\begin{equation}\label{eq:Lamperti-tube-log-ratio}
 {
 \log\frac{\Prob(\cT_\varepsilon^\Sigma(\phi,\psi))}
          {\Prob(\cT_\varepsilon(\psi))}
 =-\frac12\int_0^T
   \Tr\!\bigl((\nabla_x\Sigma)(\nabla_yv)\sigma\bigr)
             (\phi_t,\psi_t)\,\dd t+O_{\phi,\psi}(\varepsilon),
 \qquad \varepsilon\downarrow0.}
\end{equation}
\end{corollary}

\begin{proof}
{For sufficiently small $\varepsilon$, both relative
errors in \eqref{eq:main-asymptotic} and
\eqref{eq:Lamperti-OM-asymptotic} have absolute value at most $1/2$.
Since $p_m(\varepsilon)>0$, both probabilities are positive.
Cancelling $p_m(\varepsilon)$ and using
$|\log(1+r)|\leq 2|r|$ for $|r|\leq 1/2$ gives}
\[
 {\log\frac{\Prob(\cT_\varepsilon^\Sigma(\phi,\psi))}
                         {\Prob(\cT_\varepsilon(\psi))}
 =\cS[\phi,\psi]-\cS^\Sigma[\phi,\psi]
   +O_{\phi,\psi}(\varepsilon).}
\]
{Substitution of \eqref{eq:Lamperti-action-difference}
proves \eqref{eq:Lamperti-tube-log-ratio}.}
\end{proof}

{As a consistency check, we now compute the action
for the \emph{same} current-metric tube in Lamperti coordinates.
To account for the moving center in \eqref{eq:Lamperti-current-tube},
set}
\[
 \widehat U_t:=\Sigma(X_t,Y_t)-\Sigma(X_t,\psi_t).
\]
For fixed $(t,x,u)$, let $y=y(t,x,u)$ be the unique solution of
$\Sigma(x,y)=u+\Sigma(x,\psi_t)$.
By Lemma~\ref{Lamperti-red}, the drift of
$\Sigma(X_t,Y_t)$ is $\beta(X_t,\Sigma(X_t,Y_t))$, with $\beta$
defined in \eqref{eq:Lamperti-coefficients}. Since $X$ has finite
variation, the ordinary chain rule gives
\[
 \dd\Sigma(X_t,\psi_t)
 =\bigl[\nabla_x\Sigma(X_t,\psi_t)v(X_t,Y_t)
       +\sigma(X_t,\psi_t)^{-1}\dot\psi_t\bigr]\dd t.
\]
Subtracting this differential yields
\[
 \dd\widehat U_t=B(t,X_t,\widehat U_t)\,\dd t + \dd W_t,
\]
where, for $u\in\R^m$,
\[
 B(t,x,u)=\beta(x,u+\Sigma(x,\psi_t))
   -\nabla_x\Sigma(x,\psi_t)v(x,y(t,x,u))
 -\sigma(x,\psi_t)^{-1}\dot\psi_t.
\]
At $u=0$, one has $y(t,x,0)=\psi_t$ and
$\nabla_uy(t,x,0)=\sigma(x,\psi_t)$.  Hence, using
Lemma~\ref{lem:Lamperti-divergence},
\begin{equation}\label{U-hat-drift}
\begin{aligned}
 B(t,x,0)
 &=\sigma(x,\psi_t)^{-1}(\mathfrak b(x,\psi_t)-\dot\psi_t),\\
 (\divv_uB)(t,x,0)
 &=(\divv_z\beta)(x,\Sigma(x,\psi_t))
    -\Tr((\nabla_x\Sigma)\,(\nabla_yv)\,\sigma)(x,\psi_t)\\
 &=(\divv_V\mathfrak b+v\cdot\nabla_x\log\rho)(x,\psi_t).
\end{aligned}
\end{equation}
Thus differentiating the drift of the moving center
with respect to $u$ subtracts exactly the coupling trace in
$\divv_z\beta$, leaving the energy, vertical divergence and volume
terms of Theorem~\ref{thm:main} unchanged.

{The pair $(X,\widehat U)$ has horizontal drift
$v(x,y(t,x,u))$ and identity vertical diffusion. Its coefficients
are smooth, and it is non-explosive as a smooth time-dependent
transform of $(X,Y)$. The reference pair $(\phi,0)$ is admissible
because $\widehat U_0=0$, $y(t,\phi_t,0)=\psi_t$ and
$\dot\phi_t=v(\phi_t,\psi_t)$. The time-dependent version of
Theorem~\ref{thm:main} in Remark~\ref{rem:time-dependent-OM}
therefore gives, with unit volume density,}
\begin{equation*}
 {\begin{aligned}
 \Prob(\norm{\widehat U}_T<\varepsilon)
 &=p_m(\varepsilon)\exp\left\{-\frac12\int_0^T
   \bigl[|B(t,\phi_t,0)|^2+(\divv_uB)(t,\phi_t,0)\bigr]\,\dd t\right\}\\
 &\quad{}\times[1+O_{\phi,\psi}(\varepsilon)].
 \end{aligned}}
\end{equation*}
{By \eqref{eq:Lamperti-current-tube} the event on the
left is $\cT_\varepsilon(\psi)$. Substituting \eqref{U-hat-drift}
and using $R_V=0$ recovers \eqref{eq:main-asymptotic}, including
its error bound.}

If $\nabla_x\Sigma=0$, $\Sigma$ depends only on $y$,
so the two centers coincide and the actions agree.
The same is true if $\nabla_yv=0$: the horizontal equation then depends
only on $X$, so uniqueness and the common initial point imply
$X_t=\phi_t$ for all $t\in[0,T]$ almost surely, making the two tube
centers identical.
More generally, a vanishing coupling trace gives equal actions but need not
give identical events.  Finally, replacing $\Sigma$ by $\Sigma+c(x)$ leaves
\eqref{eq:Lamperti-current-tube} unchanged but generally changes
\eqref{eq:Lamperti-tube}; the normalization in
\eqref{eq:Lamperti-Jacobian-normalization} fixes this choice of tube.
For the Langevin systems with position-dependent matrix noise in
Section~\ref{subsec:position-dependent-Langevin},
Proposition~\ref{prop:position-noise-endpoint} gives necessary and
sufficient conditions for the action difference to be a boundary
term.  Under these conditions, the two actions have the same
minimizers on path classes with fixed horizontal endpoints.

\section{Examples}
\label{sec:examples}
{After recovering several classical cases, we identify the one-form
that determines the action difference for Langevin systems with
position-dependent noise. The form in
Section~\ref{subsec:double-well-channels} is not closed in general, whereas
the one in Section~\ref{subsec:winding-cylinder} is closed but not exact.}
All reference paths below have the prescribed initial point
and belong to $\cA$.

\subsection{Special cases recovering existing results}

{We first recover the additive formula and spell out
Kolmogorov's example.  We then show how to represent time-dependent
coefficients by adjoining a deterministic clock.}

\paragraph{{Constant diffusion matrix.}}
{Suppose that $\sigma$ is a constant invertible matrix.
Then $g=(\sigma\sigma^\top)^{-1}$ is constant, so the Christoffel
symbols, $R_V$ and the horizontal volume term all vanish.  Hence
$\mathfrak b=b$ and $\divv_V\mathfrak b=\divv_y b$.}
The normalized Lamperti map is
$\Sigma(x,y)=\sigma^{-1}(y-y_*)$, which is independent of $x$.
Consequently, the two tubes coincide and
\[
 \cS^\Sigma[\phi,\psi]=\cS[\phi,\psi]
 =\int_0^T\left[
    \frac12\abs{\dot\psi_t-b(\phi_t,\psi_t)}_{a^{-1}}^2
    +\frac12\divv_yb(\phi_t,\psi_t)
   \right]\dd t.
\]
{This agrees with the action obtained after a fixed
affine change of vertical coordinates in
\eqref{eq:unit-vertical-OM}; see also
Remark~\ref{rem:Lamperti-independent}.}
In particular, $\sigma=I_m$ and $b=0$ give $Y_t=y_0+W_t$,
\(
 \cT_\varepsilon(\psi)
 =\{\norm{W-(\psi-y_0)}_T<\varepsilon\}
\)
and
\(
\cS^\Sigma[\phi,\psi]=\cS[\phi,\psi]
 =\frac12\int_0^T|\dot\psi_t|^2\,\dd t.
\)
For fixed $\psi$, the tube probability is therefore independent of $v$;
the horizontal drift enters only through admissibility, and no horizontal
divergence appears.
{For $d=m$ and $v(x,y)=y$ this gives the integrated
Brownian motion model}
\[
 {Y_t=y_0+W_t,\qquad X_t=x_0+\int_0^tY_s\,\dd s,\qquad
 \mathcal L=y\cdot\nabla_x+\tfrac12\Delta_y.}
\]
{The scalar case is Kolmogorov's classical example.
Since $\psi=\dot\phi$, the action is
$\frac12\int_0^T|\ddot\phi_t|^2\,\dd t$ with
$\phi_0=x_0$ and $\dot\phi_0=y_0$.}

\paragraph{{Time-dependent coefficients via a deterministic clock.}}
{Take $d=1$, $v\equiv1$ and $x_0=0$ in
\eqref{eq:intro-system}.  Then $X_t=\phi_t=t$, so the autonomous
system contains the time-inhomogeneous elliptic equation}
\[
 \dd Y_t=b(t,Y_t)\,\dd t+\sigma(t,Y_t)\,\dd W_t.
\]
Set $g_t(y):=g(t,y)$ and
$\mathfrak b_t(y):=\mathfrak b(t,y)$.
{By \eqref{eq:generator-geometric}, the vertical generator at time $t$ is}
$\frac12\Delta_{g_t}+\mathfrak b_t\cdot\nabla_y$, and the tube is
\[
 \cT_\varepsilon(\psi)
 =\{\norm{d_{g_\cdot}(Y_\cdot,\psi_\cdot)}_T<\varepsilon\},
\]
where $d_{g_t}$ is the distance of the time-dependent metric $g_t$.
{Holding $y$ fixed, we have $\dot g_t(y)=\partial_x g(t,y)$.
Jacobi's determinant identity gives the horizontal term in
\eqref{eq:coordinate-Lagrangian} as}
\[
 {\frac12\partial_x\log\rho(t,y)
 =\frac14\Tr\bigl(g_t(y)^{-1}\dot g_t(y)\bigr)
 =\frac14\Tr_{g_t}\dot g_t(y).}
\]
{Thus, the OM Lagrangian \eqref{eq:coordinate-Lagrangian} becomes}
\begin{equation}\label{eq:clock-Lagrangian}
 L(t,y;u)
 =\frac12|u-\mathfrak b_t(y)|_{g_t(y)}^2
  +\frac12\divv_{g_t}\mathfrak b_t(y)
  {+\frac14\Tr_{g_t}\dot g_t(y)-\frac1{12}R_{g_t}(y).}
\end{equation}
This
recovers the OM action and tube asymptotic of
\cite[Theorem~1, p.~106]{Coulibaly2014} on Euclidean space.
For an explicit check of the volume term, take $m=1$, $b=0$,
$\sigma(x,y)=e^{\kappa x}$, and $\psi_t\equiv y_0$.
Then $g(x,y)=e^{-2\kappa x}$, $\rho(x,y)=e^{-\kappa x}$, and
\[
 U_t:=e^{-\kappa t}(Y_t-y_0),
 \qquad
 \dd U_t=\dd W_t-\kappa U_t\,\dd t,
 \qquad d_{X_t}(Y_t,y_0)=|U_t|.
\]
Stop the Girsanov change of measure at the first exit from
$(-\varepsilon,\varepsilon)$.  On $\{\norm{W}_T<\varepsilon\}$,
its logarithm for this Ornstein--Uhlenbeck drift is
\[
 -\kappa\int_0^T W_t\,\dd W_t
 -\frac{\kappa^2}{2}\int_0^T W_t^2\,\dd t
 =\frac{\kappa T}{2}-\frac{\kappa}{2}W_T^2
   -\frac{\kappa^2}{2}\int_0^T W_t^2\,\dd t
 =\frac{\kappa T}{2}+O(\varepsilon^2).
\]
Consequently,
\[
 \Prob\bigl(\cT_\varepsilon(\psi)\bigr)
 =p_1(\varepsilon)\exp\{\kappa T/2+O(\varepsilon^2)\},
\]
confirming the sign and coefficient of the volume term in
\eqref{eq:clock-Lagrangian}.

\subsection{Multidimensional Langevin systems with position-dependent noise}
\label{subsec:position-dependent-Langevin}

Let $d=m\geq1$ and consider
\[
\left\{
 \begin{aligned}
 \dd X_t&=Y_t\,\dd t,\\
 \dd Y_t&=b(X_t,Y_t)\,\dd t+\sigma(X_t)\,\dd W_t,
 \qquad X_t,Y_t\in\R^m.
 \end{aligned}
\right.
\]
Here $W$ is an $m$-dimensional Brownian motion,
$b{\colon}\R^{2m}\to\R^m$ is smooth, and
$\sigma{\colon}\R^m\to\operatorname{GL}(m,\R)$ is a smooth field of
invertible matrices.  Assume that the solution is non-explosive on
$[0,T]$, as required by Assumption~\ref{ass:smooth}.
Admissibility is simply $\dot\phi_t=\psi_t$.

\textit{Current-metric calculation.}
The vertical metric is constant in $y$ for each fixed $x$, and
\[
 \begin{gathered}
 g(x,y)=\sigma(x)^{-\top}\sigma(x)^{-1},\qquad
 \rho(x,y)=|\det\sigma(x)|^{-1},\qquad
 \mathfrak b(x,y)=b(x,y),\qquad R_V=0.
 \end{gathered}
\]
Its distance is
$d_x(y_1,y_2)=|\sigma(x)^{-1}(y_1-y_2)|$.
{Since $\rho$ is independent of $y$, the two first-order
terms in \eqref{eq:coordinate-Lagrangian} satisfy}
\(
 {\divv_V\mathfrak b=\divv_y b,
 v\cdot\nabla_x\log\rho=-y\cdot\nabla_x\log|\det\sigma|.}
\)
Theorem~\ref{thm:main} therefore gives the tube
\[
 \cT_\varepsilon(\psi)
 =\left\{\left\|\sigma(X_\cdot)^{-1}
       (Y_\cdot-\psi_\cdot)\right\|_T<\varepsilon\right\}
\]
and the action
\begin{equation}\label{eq:example-position-current-action}
 {\cS[\phi,\psi]=\frac12\int_0^T
 \Bigl[|\sigma^{-1}(\dot\psi_t-b)|^2+\divv_y b
       -\psi_t\cdot\nabla_x\log|\det\sigma|\Bigr]\,\dd t.}
\end{equation}
{Here the coefficients are evaluated at $(\phi_t,\psi_t)$,
with $\sigma$ depending only on $\phi_t$.}

\textit{Lamperti calculation.}
Fix the normalization $y_*=0$ and take
$\Sigma(x,y)=\sigma(x)^{-1}y$ throughout this subsection.
Then $\nabla_y\Sigma(x,y)=\sigma(x)^{-1}$, and
$(x,y)\mapsto(x,\Sigma(x,y))$ has the global smooth inverse
$(x,z)\mapsto(x,\sigma(x)z)$.
Thus Assumption~\ref{ass:Lamperti-compatible} holds.
The process $U_t=\sigma(X_t)^{-1}Y_t$ satisfies
\[
\begin{gathered}
 \dd U_t=\beta(X_t,U_t)\,\dd t+\dd W_t,
 \\
 \beta(x,\Sigma(x,y))
 =\sigma(x)^{-1}b(x,y)
   +\bigl[(y\cdot\nabla_x)\sigma^{-1}(x)\bigr]y.
\end{gathered}
\]
For $\varphi_t=\sigma(\phi_t)^{-1}\psi_t$, the chain rule gives
\[
 \dot\varphi_t-\beta(\phi_t,\varphi_t)
 =\sigma(\phi_t)^{-1}(\dot\psi_t-b(\phi_t,\psi_t)).
\]
{View each column $\sigma_k$ as a vector field on $\R^m$
and set}
\begin{equation}\label{eq:position-noise-field}
 {h_\sigma(x):=\sigma(x)^{-\top}
 \bigl(\divv_x\sigma_1(x),\ldots,\divv_x\sigma_m(x)\bigr)^\top.}
\end{equation}
{Using $\partial_{x^j}\sigma^{-1}
=-\sigma^{-1}(\partial_{x^j}\sigma)\sigma^{-1}$ and
$\sigma^j_i(\sigma^{-1})^i_l=\delta^j_l$, we obtain}
\begin{equation}\label{eq:position-noise-trace}
 {
 \Tr\bigl(\nabla_x\Sigma(x,y)\,\sigma(x)\bigr)
 =\sigma^j_i(x)\,\partial_{x^j}(\sigma^{-1})^i_k(x)\,y^k
 =-(\divv_x\sigma_k)(x)
       \bigl(\sigma(x)^{-1}y\bigr)^k=-h_\sigma(x)\cdot y.}
\end{equation}
Consequently, Lemma~\ref{lem:Lamperti-divergence} gives
\[
 (\divv_z\beta)(x,\Sigma(x,y))
 =\divv_yb(x,y)
  -y\cdot\nabla_x\log|\det\sigma|(x)-h_\sigma(x)\cdot y.
\]
{Applying Theorem~\ref{thm:Lamperti-OM} with this
global Lamperti map gives the tube}
\[
 \cT_\varepsilon^\Sigma(\phi,\psi)
 =\left\{\left\|\sigma(X_\cdot)^{-1}Y_\cdot
       -\sigma(\phi_\cdot)^{-1}\psi_\cdot\right\|_T
       <\varepsilon\right\}
\]
and the action
\begin{equation}\label{eq:example-position-Lamperti-action}
\begin{aligned}
 \cS^\Sigma[\phi,\psi]=\frac12\int_0^T\Bigl[&
 \bigl|\sigma(\phi_t)^{-1}
       (\dot\psi_t-b(\phi_t,\psi_t))\bigr|^2
 +\divv_yb(\phi_t,\psi_t)\\
 &-\psi_t\cdot\nabla_x\log|\det\sigma|(\phi_t)
  -h_\sigma(\phi_t)\cdot\psi_t
 \Bigr]\,\dd t.
\end{aligned}
\end{equation}

\textit{Action difference and most probable transition paths.}
Subtracting \eqref{eq:example-position-current-action} from
\eqref{eq:example-position-Lamperti-action} and using
$\dot\phi_t=\psi_t$ gives
\begin{equation}\label{eq:example-position-action-difference}
 \cS^\Sigma[\phi,\psi]-\cS[\phi,\psi]
 =-\frac12\int_0^T h_\sigma(\phi_t)\cdot\dot\phi_t\,\dd t.
\end{equation}
{By \eqref{eq:position-noise-trace}, this agrees with
Corollary~\ref{cor:Lamperti-tube-ratio}.}
{The one-form $h_\sigma(x)\cdot\dd x$ is determined
by $\sigma$ alone, but its integral may depend on the entire
horizontal path.}
If this integral is path-independent, then
the two actions differ by a constant on every common admissible path
class with $\phi_0=x_0$ and $\phi_T=x_T$ fixed.  They therefore have
the same constrained minimizers, whenever these exist, including
when the terminal velocity $\psi_T$ is also prescribed.
In the OM variational sense, the two tube geometries then select
the same most probable transition paths and give the same
asymptotic relative likelihoods within that path class, although
the tube events themselves can differ.  The following proposition
characterizes exactly when this endpoint property holds.

\begin{proposition}[Endpoint criterion for Langevin actions]
\label{prop:position-noise-endpoint}
Under the assumptions and normalization of this subsection, let
$h_\sigma$ be defined by \eqref{eq:position-noise-field}.
The following conditions are equivalent:
\begin{enumerate}
 \item[(i)] On $\cA$, the difference
 $\cS^\Sigma[\phi,\psi]-\cS[\phi,\psi]$ depends only on the terminal
 horizontal position $\phi_T$.
 \item[(ii)] The one-form $h_\sigma(x)\cdot\dd x$ is closed:
 \begin{equation}\label{eq:position-noise-closedness}
  \partial_{x^i}h_\sigma^j
  =\partial_{x^j}h_\sigma^i,
  \qquad 1\leq i,j\leq m.
 \end{equation}
 \item[(iii)] The vector field $h_\sigma$ is a gradient: there is
 $F\in C^\infty(\R^m)$ such that
 $h_\sigma=\nabla_xF$.
 \item[(iv)] There is $\mu\in C^\infty(\R^m;(0,\infty))$ such that
 \[
  \divv_x(\mu\sigma_k)=0,
  \qquad k=1,\ldots,m.
 \]
\end{enumerate}
One may take $\mu=e^{-F}$, and then
\begin{equation}\label{eq:position-noise-boundary-term}
 \cS^\Sigma[\phi,\psi]-\cS[\phi,\psi]
 =\frac12\log\frac{\mu(\phi_T)}{\mu(x_0)}.
\end{equation}
In particular, the two actions have the same minimizers on any
common admissible path class with fixed horizontal endpoints.
\end{proposition}

\begin{proof}
Suppose \textup{(i)} holds.  Fix a smooth horizontal path $\phi$ with
$\phi_0=x_0$ and $\dot\phi_0=y_0$, and set $\psi=\dot\phi$.
For any $\eta\in C_c^\infty((0,T);\R^m)$, the perturbed pair
$(\phi+r\eta,\psi+r\dot\eta)$ remains in $\cA$ and has the same
horizontal endpoints.  {The first variation of
\eqref{eq:example-position-action-difference} therefore vanishes.
Differentiating at $r=0$ and integrating by parts
using $\eta_0=\eta_T=0$, we obtain}
\[
 {\begin{aligned}
 0&=\int_0^T\left[
   \sum_{i,j=1}^m\partial_{x^i}h_\sigma^j(\phi_t)\eta_t^i\dot\phi_t^j
   +h_\sigma(\phi_t)\cdot\dot\eta_t\right]\dd t=\int_0^T\sum_{i,j=1}^m
  \bigl[\partial_{x^i}h_\sigma^j-\partial_{x^j}h_\sigma^i\bigr](\phi_t)
  \eta_t^i\dot\phi_t^j\,\dd t.
 \end{aligned}}
\]
{The fundamental lemma of the calculus of variations
implies that the coefficient of each $\eta_t^i$ vanishes for every
$t\in(0,T)$.  Fix such a $t$.  For arbitrary $x,u\in\R^m$, cubic
Hermite interpolation gives a polynomial path with
$(\phi_0,\dot\phi_0)=(x_0,y_0)$ and $(\phi_t,\dot\phi_t)=(x,u)$.
Thus the matrix in brackets at $x$ annihilates every $u$, proving
\textup{(ii)}.}

Assuming \textup{(ii)}, define
\[
 F(x):=\int_0^1
 h_\sigma\bigl(x_0+(x-x_0)s\bigr)\cdot(x-x_0)\,\dd s.
\]
Differentiation under the integral sign and
\eqref{eq:position-noise-closedness} give $\nabla_xF=h_\sigma$,
proving \textup{(iii)}.  Conversely, \textup{(iii)} implies
\textup{(ii)} by equality of mixed derivatives and implies
\textup{(i)} by the chain rule in
\eqref{eq:example-position-action-difference}.

Finally, for every smooth positive $\mu$,
\[
 \divv_x(\mu\sigma_k)
 =\mu\bigl[\divv_x\sigma_k+\sigma_k\cdot\nabla_x\log\mu\bigr].
\]
Since $\sigma$ is invertible, these divergences all vanish if and
only if $h_\sigma=-\nabla_x\log\mu$.  This proves the equivalence
of \textup{(iii)} and \textup{(iv)} with $\mu=e^{-F}$.
Formula \eqref{eq:position-noise-boundary-term} follows by integrating
the total derivative in \eqref{eq:example-position-action-difference}.
\end{proof}

Condition \textup{(iv)} says that all columns of $\sigma$, viewed
as vector fields on the position space, are divergence-free with
respect to the same volume density $\mu(x)\dd x$.
Under the equivalent conditions, the
Lagrangians differ along admissible paths by
$-\frac12\frac{\mathrm d}{\mathrm dt}F(\phi_t)$, a gauge
transformation.  
{Moreover, the probabilities need not agree even if the
fixed-endpoint minimizers do:}
\[
 {\frac{\Prob(\cT_\varepsilon^\Sigma(\phi,\psi))}
                       {\Prob(\cT_\varepsilon(\psi))}
 =\sqrt{\frac{\mu(x_0)}{\mu(\phi_T)}}\,
   [1+O_{\phi,\psi}(\varepsilon)].}
\]

The following coefficient classes give explicit
sufficient conditions.

\paragraph{A scalar amplitude times a divergence-free matrix field.}
Let $\sigma(x)=\lambda(x)C(x)$, where $\lambda>0$ is smooth and
$C(x)$ is a smooth invertible matrix field whose columns satisfy
$\divv_x C_k=0$ for all $k$.  Since
$\divv_x\sigma_k=C_k\cdot\nabla_x\lambda$,
\eqref{eq:position-noise-field} gives
\[
 h_\sigma=(\lambda C)^{-\top}C^{\top}\nabla_x\lambda
 =\nabla_x\log\lambda.
\]
Taking $F=\log\lambda$ in \eqref{eq:position-noise-boundary-term}
yields
\[
 \cS^\Sigma[\phi,\psi]-\cS[\phi,\psi]
 =-\frac12\log\frac{\lambda(\phi_T)}{\lambda(x_0)}.
\]
In particular, every constant invertible matrix $C$ has
divergence-free columns, so this includes a common scalar amplitude
with constant mixing.  It covers isotropic noise with $C=I_m$.

\paragraph{Coordinatewise amplitudes with constant mixing.}
Let
\[
 \sigma(x)=\operatorname{diag}
 \bigl(\lambda_1(x^1),\ldots,\lambda_m(x^m)\bigr)C,
 \qquad \lambda_i>0.
\]
Here $C$ is any constant invertible matrix, and each scalar amplitude
depends only on its corresponding coordinate.
Then
\[
 h_\sigma^i(x)=\frac{\lambda_i'(x^i)}{\lambda_i(x^i)},
 \qquad
 F(x)=\sum_{i=1}^m\log\lambda_i(x^i).
\]
Since $F(x)=\log|\det\sigma(x)|-\log|\det C|$, it follows that
\[
 \cS^\Sigma[\phi,\psi]-\cS[\phi,\psi]
 =-\frac12\log\frac{|\det\sigma(\phi_T)|}{|\det\sigma(x_0)|}.
\]
The choice $C=I_m$ gives the coordinatewise diagonal case.

\paragraph{Divergence-free columns.}
If $\divv_x\sigma_k=0$ for every $k$, then $h_\sigma=0$.
One may take $F=0$ and $\mu=1$, and the two actions coincide on
all of $\cA$, even without fixing the terminal horizontal position.
A nonconstant, non-diagonal example in dimension two is
\[
 \sigma(x^1,x^2)=\begin{pmatrix}1&\tanh x^2\\0&1\end{pmatrix},
\]
whose columns both have zero divergence.

\subsection{Competing transition paths in a double-well potential}
\label{subsec:double-well-channels}

Consider the planar Langevin system
\[
 \dd X_t=Y_t\,\dd t,\qquad
 \dd Y_t=(-\gamma Y_t-\nabla_x U_\lambda(X_t))\,\dd t
  +\sqrt{2D}\,s(X_t)\,\dd W_t ,
\]
where $\gamma,D>0$, {$\kappa\in\R$} and, for $x=(x^1,x^2)$,
\[
\begin{aligned}
 U_\lambda(x)&=\tfrac32(|x|^2-1)^2+\tfrac12(x^2)^2
 +\tfrac{\lambda}{3}(x^2)^3,\\
 s(x)&=\operatorname{diag}(e^{\kappa f(x)},e^{-\kappa f(x)}),
 \qquad f(x)=\tanh(x^1)\tanh(x^2).
\end{aligned}
\]
For $|\lambda|<1$ the wells at $(-1,0)$ and $(1,0)$ are connected
by two routes passing near the saddles on the positive and negative
$x^2$-axis. We prescribe these wells as the initial and terminal
positions of the reference paths and impose zero velocity at both ends.
{The mechanical energy $H(x,y)=|y|^2/2+U_\lambda(x)$
has compact sublevel sets because the quartic term dominates at
infinity. Since $s$ is bounded, the generator satisfies}
\[
 {\mathcal L H(x,y)
 =-\gamma|y|^2+D\Tr\bigl(s(x)s(x)^\top\bigr)\leq C.}
\]
{Stopping at the first time $H$ reaches $N$ and applying
It\^o's formula bounds the probability of reaching that level by time
$T$ by $(H(X_0,Y_0)-\inf H+CT)/(N-\inf H)$. Letting $N\to\infty$
proves non-explosion.}

\begin{figure}[htbp]
 \centering
 \includegraphics[width=.96\linewidth]{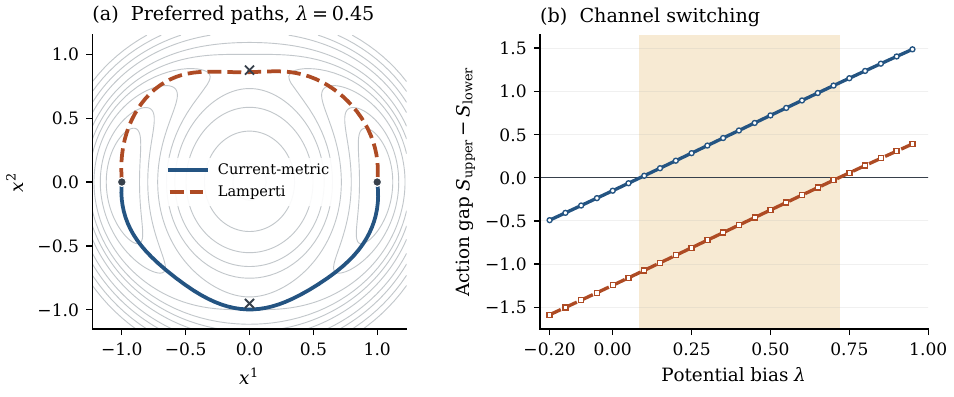}
 \caption{Transition paths between the two wells.
 Panel (a) shows the current-metric (solid) and Lamperti (dashed)
 Euler--Lagrange solutions at $\lambda=0.45$. Crosses mark the saddles.
 In panel (b) each symbol gives the upper-minus-lower action
 difference evaluated on the corresponding Euler--Lagrange solutions.
 Shading marks the interval of opposite rankings.}
 \label{fig:double-well-channels}
\end{figure}

The normalized Lamperti map is $\Sigma(x,y)=(2D)^{-1/2}s(x)^{-1}y$.
{Equations~\eqref{eq:example-position-current-action}
and~\eqref{eq:example-position-action-difference} give, for
$\psi=\dot\phi$ and}
$r_t=\ddot\phi_t+\gamma\dot\phi_t+\nabla_x U_\lambda(\phi_t)$,
\[
\begin{aligned}
 \cS[\phi,\dot\phi]
   &=\frac{1}{4D}\int_0^T |s(\phi_t)^{-1}r_t|^2\,\dd t-\gamma T,\\
 \cS^\Sigma[\phi,\dot\phi]-\cS[\phi,\dot\phi]
   &=\frac{\kappa}{2}\int_0^T
       \bigl[-(\partial_{x^1}f)(\phi_t)\dot\phi_t^1
             +(\partial_{x^2}f)(\phi_t)\dot\phi_t^2\bigr]\,\dd t.
\end{aligned}
\]
{Set $u=\tanh x^1$ and $w=\tanh x^2$. The correction
is $\frac{\kappa}{2}\int_\phi(u\,\dd w-w\,\dd u)$. For any fixed
pair of upper and lower paths with the same endpoints, follow the
upper path forward and the lower path backward in the $(u,w)$-plane.
By Green's formula, the upper correction minus the lower correction
is $\kappa$ times the signed area of this loop. The loop in
Figure~\ref{fig:double-well-channels}(a) is clockwise, so the
correction favors the upper path when $\kappa>0$.}

{To compute the stationary paths, set $M=(ss^\top)^{-1}$ and}
\[
 {p_t=\frac{M(\phi_t)r_t}{2D},\qquad
 c_t^i=\frac{r_t^\top(\partial_{x^i}M)(\phi_t)r_t}{4D},
 \quad i=1,2.}
\]
The Euler--Lagrange equation for the current-metric action $\cS$ is
\begin{equation*}
 \ddot p_t-\gamma\dot p_t+(\nabla_x^2 U_\lambda)(\phi_t)p_t+c_t=0.
\end{equation*}
For the Lamperti action $\cS^\Sigma$, variation of the signed-area
term gives the Euler--Lagrange equation
\begin{equation*}
 \ddot p_t-\gamma\dot p_t+(\nabla_x^2 U_\lambda)(\phi_t)p_t+c_t
 -\kappa\,(\partial_{x^1}\partial_{x^2}f)(\phi_t)\,J\dot\phi_t=0,
\end{equation*}
where $J(v^1,v^2)=(-v^2,v^1)$.

We took $T=6$, $D=0.12$, $\gamma=1$ and $\kappa=0.55$.
{At $\lambda=0.45$ we computed an upper and a lower
stationary branch for each action. Figure~\ref{fig:double-well-channels}(a)
shows the lower-action solution in each pair: the lower channel for
$\cS$ and the upper channel for $\cS^\Sigma$. This comparison is
restricted to the computed branches and does not establish global
minimality.}

{The area identity compares the two actions on the
same pair of paths. In contrast, Figure~\ref{fig:double-well-channels}(b)
plots the upper-minus-lower action difference for each functional
on its own stationary branches. The branches exchange order at
$\lambda\approx0.087$ for $\cS$ and $\lambda\approx0.717$ for
$\cS^\Sigma$. Between these values the two rankings are opposite.
}

\subsection{Winding selection on a cylinder}
\label{subsec:winding-cylinder}

On the cylinder $(\R/2\pi\mathbb Z)\times\R$, the two actions can select
different winding numbers even when they have the same Euler--Lagrange
equation. Write $X_t=(\Theta_t\bmod 2\pi,Z_t)$ for position and
$Y_t\in\R^2$ for velocity in the angular and axial directions. On the
cover, with $(\Theta_0,Z_0)=(0,0)$ and $Y_0=0$, consider
\[
 \dd(\Theta_t,Z_t)=Y_t\,\dd t,\qquad
 \dd Y_t=\sqrt{2D}\,R(\kappa Z_t)\,\dd W_t ,
\]
where {$D>0$, $\kappa\in\R$ and} $R(\vartheta)$ is counterclockwise rotation through $\vartheta$.
The stochastic integral of $R(\kappa Z_t)$ against $W_t$ is a
standard planar Brownian motion. Thus the law of $(X,Y)$ and the
current-metric tube are independent of $\kappa$. The Lamperti map
$\Sigma((\theta,z),y)=(2D)^{-1/2}R(-\kappa z)y$ compares velocities
in a frame rotating with the axial coordinate.

{The coefficients and tube events are invariant under
angular translations by $2\pi$. We therefore apply
Theorems~\ref{thm:main} and~\ref{thm:Lamperti-OM} on the Euclidean
cover for each fixed reference lift. The Brownian representation
above gives non-explosion, and the Lamperti map has the global smooth
inverse $y=\sqrt{2D}\,R(\kappa z)u$ in the velocity variable.}
Write $\phi=(\theta,z)$ for the reference lift starting at $(0,0)$.
Returning to the same point on the cylinder with zero velocity allows
$\phi_T=(2\pi n,0)$, $n\in\mathbb Z$, with $\dot\phi_0=\dot\phi_T=0$.
For $\sigma=\sqrt{2D}\,R(\kappa z)$,
\eqref{eq:position-noise-field} gives $h_\sigma=(\kappa,0)^\top$.
Consequently,
\[
 \cS[\phi,\dot\phi]=\frac{1}{4D}\int_0^T|\ddot\phi_t|^2\,\dd t,
 \qquad \cS^\Sigma[\phi,\dot\phi]-\cS[\phi,\dot\phi]
 =-\frac{\kappa}{2}\int_\phi\dd\theta=-\pi\kappa n .
\]
The one-form $\dd\theta$ is closed on the cylinder and integrates to
$2\pi$ around a positive circuit. Within each winding class the
correction is constant. The Euler--Lagrange equation is therefore
$\frac{\dd^4}{\dd t^4}\phi=0$ for both actions, and strict convexity on the clamped
class gives the same minimizers
\[
 \phi^{[n]}_t=\left(2\pi n\left(\frac{3t^2}{T^2}-\frac{2t^3}{T^3}\right),\,0\right).
\]
Writing $\mu=\kappa DT^3/(12\pi)$, we obtain the two classwise minima
\[
 \cS[\phi^{[n]},\dot\phi^{[n]}]=\frac{12\pi^2}{DT^3}\,n^2,\qquad
 \cS^\Sigma[\phi^{[n]},\dot\phi^{[n]}]
   =\frac{12\pi^2}{DT^3}\,(n^2-\mu n).
\]
{The current-metric minimizer is the constant path.} The Lamperti minimizers
have winding numbers nearest to $\mu/2$, with two minimizers at odd
integer values of $\mu$. We fix $T=4$ and $D=2.5$ and vary
the rotation rate $\kappa$, so that $\mu$ varies at fixed diffusion
law and observation time. At $\kappa=0.12\pi$ ($\mu=1.6$), the
Lamperti minimizer makes one positive circuit, with action $-0.444$
compared with $0$ for the stationary path.

{Let $P_n^g$ and $P_n^\Sigma$ denote the current-metric
and Lamperti tube probabilities at radius $\varepsilon$ about
$(\phi^{[n]},\dot\phi^{[n]})$. For fixed $n,\kappa$,
Corollary~\ref{cor:Lamperti-tube-ratio} gives
$\log(P_n^\Sigma/P_n^g)=\pi\kappa n+O(\varepsilon)$.
At rest the two events coincide exactly. Comparing one positive
circuit with rest in each geometry thus gives, by
\eqref{eq:main-asymptotic},}
\[
 {\log\frac{P_1^g}{P_0^g}
 =-\frac{12\pi^2}{DT^3}+O(\varepsilon),\qquad
 \log\frac{P_1^\Sigma}{P_0^\Sigma}
 =\frac{12\pi^2}{DT^3}(\mu-1)+O(\varepsilon).}
\]
{For fixed $\mu>1$ and sufficiently small radii, the
Lamperti tube favors one positive circuit over rest, whereas the
current-metric tube favors rest. For $\mu<1$ both favor rest in
this comparison. At $\mu=1$ the Lamperti limit gives no strict ranking.}

\begin{figure}[!htbp]
 \centering
 \includegraphics[width=.90\linewidth]{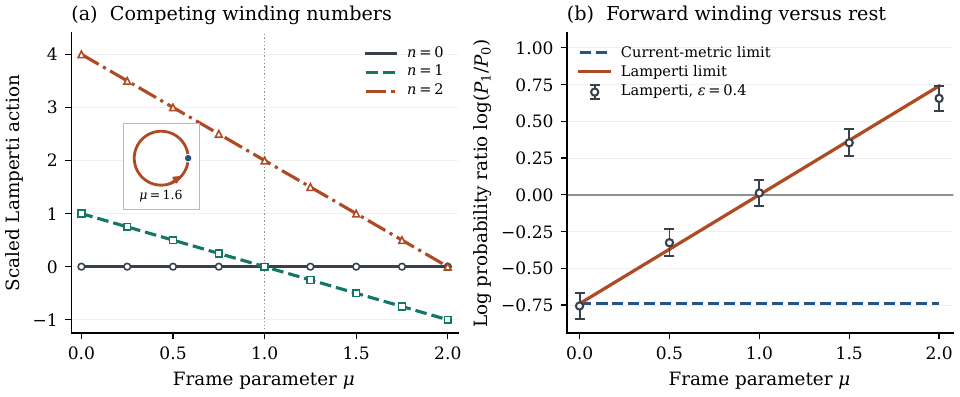}
 \caption{Winding selection for $T=4$ and $D=2.5$.
 {(a) Scaled Lamperti minima $n^2-\mu n$ (lines) and
 their discrete approximations (symbols). At $\mu=1.6$ the inset
 shows the current-metric minimizer at rest and the Lamperti
 minimizer making one positive circuit. (b) Limiting log probability
 ratios (lines) and Lamperti estimates at $\varepsilon=0.40$ (symbols).
 Error bars give approximate $95\%$ Monte Carlo confidence intervals
 for the log ratios of the grid-monitored tube probabilities.}}
 \label{fig:winding-cylinder}
\end{figure}

{At $\varepsilon=0.40$, the grid estimates of the Lamperti
log ratio in Figure~\ref{fig:winding-cylinder}(b) are $-0.326$ at
$\mu=0.5$ and $0.354$ at $\mu=1.5$ (Monte Carlo standard errors
$0.048$ and $0.047$). 
}

\section{Reduction to a Euclidean small-ball problem}
\label{sec:euclidean-reduction}
Although the state space of \eqref{eq:model} is Euclidean, the tube
\eqref{eq:current-tube} is defined by the Riemannian distance on the
vertical space with the metric $g(X_t,\cdot)$.  We now construct a coordinate process whose
Euclidean norm is exactly this distance on a sufficiently small tube.  The
corresponding construction for a nondegenerate elliptic diffusion on a fixed manifold is
given in \cite[Section~3.2.1, pp.~317--318]{Capitaine2000}.  Here the vertical
metric also depends on the random horizontal position $X_t$, so this dependence and
the degenerate equation for $X$ must remain in the transformed system.  Fix
$(\phi,\psi)\in\cA$ throughout this section.

\subsection{Moving normal coordinates on the vertical space}
\label{subsec:moving-normal-coordinates}

Fix a horizontal position $x\in\R^d$ and consider the vertical
space $\R^m$ with the metric $g(x,\cdot)$.  For $y\in\R^m$ and
a tangent vector $w\in T_y\R^m\simeq\R^m$ sufficiently close to zero,
let $\gamma_s$ be the geodesic with initial point $y$ and initial
velocity $w$; in the vertical coordinates it solves
\begin{equation}\label{eq:fibre-geodesic}
 \ddot \gamma_s^i
 +\Gamma^i_{jk}(x,\gamma_s)
   \dot \gamma_s^j\dot \gamma_s^k=0,
 \qquad \gamma_0=y,\quad \dot \gamma_0=w.
\end{equation}
For $w$ in a sufficiently small neighborhood of zero, this solution
exists on $[0,1]$.  Define
\begin{equation*}
 \exp_y^{g(x,\cdot)}(w):=\gamma_1.
\end{equation*}
Smooth dependence on the initial data and the parameter $x$ makes this
a smooth local map, with $\exp_y^{g(x,\cdot)}(0)=y$ and differential
$D\exp_y^{g(x,\cdot)}(0)=\mathrm{id}_{T_y\R^m}$.
It is a diffeomorphism from a sufficiently small neighborhood of zero
onto a neighborhood of $y$. Note that we only use this local exponential map and do not
assume the completeness of the vertical metric.

For $t\in[0,T]$ and $x$ near $\phi_t$, define
\begin{equation}\label{eq:reduction-chart}
 \Psi(t,x,z)
 :=\exp_{\psi_t}^{g(x,\cdot)}
   \bigl(a(x,\psi_t)^{1/2}z\bigr).
\end{equation}
The square root is the symmetric positive square root.  Since
$g(x,\psi_t)=a(x,\psi_t)^{-1}$,
\begin{equation}\label{eq:chart-isometry}
 \bigl(a(x,\psi_t)^{1/2}u\bigr)^{\top}
 g(x,\psi_t)
 \bigl(a(x,\psi_t)^{1/2}w\bigr)=u\cdot w,
 \qquad u,w\in\R^m.
\end{equation}
Thus $a(x,\psi_t)^{1/2}{\colon}\R^m\to T_{\psi_t}\R^m$ is an
isometry from the Euclidean inner product to $g(x,\psi_t)$.  Since the differential of the exponential map at the origin is
the identity, {we have}
\begin{equation}\label{eq:chart-centre-derivatives}
 \Psi(t,x,0)=\psi_t,
 \qquad
 \nabla_z\Psi(t,x,0)=a(x,\psi_t)^{1/2}.
\end{equation}
Differentiating the first identity with respect to $x$ and $t$, with
$z=0$ fixed, gives
\begin{equation*}
 \nabla_x\Psi(t,x,0)=0,
 \qquad
 \partial_t\Psi(t,x,0)=\dot\psi_t.
\end{equation*}

We next justify that one chart size works for all $t$.  The coefficients
of the geodesic equation \eqref{eq:fibre-geodesic} are smooth in $(x,y)$;
hence its solution, and therefore the map in
\eqref{eq:reduction-chart}, depend smoothly on $(t,x,z)$ wherever they
are defined.  {By \eqref{eq:chart-centre-derivatives},
the differential of $(t,x,z)\mapsto(t,x,\Psi(t,x,z))$ is invertible
at every $(t,\phi_t,0)$. The inverse function theorem gives product
neighborhoods $U_i\times B_{r_i}(0)$ on which this map is a
diffeomorphism onto its image. Choose finitely many so that the $U_i$
cover the compact graph $\{(t,\phi_t):0\leq t\leq T\}$. Choose
$\delta>0$ so that $|x-\phi_t|<2\delta$ implies $(t,x)\in\bigcup_i U_i$
for all $t\in[0,T]$, and choose $3r<\min_i r_i$ with $r>0$.
For every such $(t,x)$ the chart is thus defined and one-to-one on
$B_{3r}(0)$, a neighborhood of $\overline B_{2r}(0)$. We will show
below that its restriction to $B_{2r}(0)$ has image}
\begin{equation}\label{eq:normal-ball-image}
 \Psi(t,x,B_{2r}(0))
 =\{y\in\R^m:d_x(y,\psi_t)<2r\}{.}
\end{equation}
{Write $\Theta(t,x,\cdot)$ for the inverse on the chart
image. The local inverses agree on overlaps by injectivity in $z$,
so $\Theta$ is jointly smooth.} Thus
\begin{equation}\label{eq:chart-inverse-identities}
 \Theta(t,x,\Psi(t,x,z))=z,
 \qquad
 \Psi(t,x,\Theta(t,x,y))=y.
\end{equation}
{Differentiating the first identity at $z=0$ gives
$\nabla_y\Theta(t,x,\psi_t)\nabla_z\Psi(t,x,0)=I_m$.
It follows from \eqref{eq:chart-centre-derivatives} that}
\begin{equation}\label{eq:inverse-centre-derivatives}
 \nabla_y\Theta(t,x,\psi_t)=a(x,\psi_t)^{-1/2}.
\end{equation}
Similarly, differentiating $\Theta(t,x,\psi_t)=0$ in $x$ and in $t$ gives
\begin{equation*}
 \nabla_x\Theta(t,x,\psi_t)=0,
 \qquad
 \partial_t\Theta(t,x,\psi_t)
 =-a(x,\psi_t)^{-1/2}\dot\psi_t.
\end{equation*}

{For fixed $(t,x)$, the differential of the chart sends
a tangent vector $w$ at $z$ to $\nabla_z\Psi(t,x,z)w$ at $\Psi(t,x,z)$.
Taking the $g(x,\cdot)$-inner product of the images of two such vectors
gives the pullback metric $\widetilde g$ in the $z$-coordinates:}
\begin{equation}\label{eq:pulled-metric}
 \widetilde g(t,x,z)
 =(\nabla_z\Psi(t,x,z))^{\top}
   g(x,\Psi(t,x,z))\nabla_z\Psi(t,x,z).
\end{equation}
Equations \eqref{eq:chart-isometry} and
\eqref{eq:chart-centre-derivatives} imply
\begin{equation*}
 \widetilde g(t,x,0)=I_m.
\end{equation*}
The first metric derivatives vanish for a separate reason: these are
Riemannian normal coordinates.  For each fixed $(t,x)$, the radial
lines $s\mapsto sz$ are affinely parameterized geodesics.  The geodesic
equation at the origin and the symmetry of the Levi--Civita connection
therefore imply that all Christoffel symbols in these coordinates vanish
at $z=0$.  Metric compatibility then gives
\begin{equation}\label{eq:normal-centre-metric-derivatives}
 \nabla_z\widetilde g(t,x,0)=0.
\end{equation}
Equivalently, this follows from the metric expansion displayed in
\cite[Section~3.3, p.~320]{Capitaine2000}.

For fixed $(t,x)$, these are Riemannian normal coordinates based on an
orthonormal frame at $\psi_t$.  Write $\widetilde g_{ij}(t,x,z)$
and $\widetilde g^{ij}(t,x,z)$ for the entries of the metric
matrix \eqref{eq:pulled-metric} and its inverse, and let
$\Ric_{ij}(t,x,z)$ be the Ricci tensor components in the same
$z$-coordinates.  The curvature sign convention used in
Subsection~\ref{subsec:current-fiber-result} agrees with the following
normal-coordinate volume expansion:
\begin{equation*}
 \sqrt{\det\widetilde g(t,x,z)}
 =1-\frac16\Ric_{ij}(t,x,0)z^i z^j+O(|z|^3).
\end{equation*}
The scalar curvature is the contraction
\[
 R_V(x,\Psi(t,x,z))
 =\widetilde g^{ij}(t,x,z)\Ric_{ij}(t,x,z).
\]

{We now prove \eqref{eq:normal-ball-image} and the
distance formula using the Gauss lemma
\cite[Chapter~3, Lemma~3.5, p.~69]{doCarmo1992}.}  For $|z|<2r$, set
\[
 \gamma_s:=\Psi(t,x,sz),\qquad 0\leq s\leq1.
\]
It is the geodesic with initial velocity
$a(x,\psi_t)^{1/2}z$.  Its speed is constant, so
\begin{align*}
 \operatorname{Length}_{g(x,\cdot)}[\gamma]
 &=\int_0^1|\dot \gamma_s|_{g(x,\gamma_s)}\,\dd s
   =|a(x,\psi_t)^{1/2}z|_{g(x,\psi_t)}
   =|z|.                                     
\end{align*}
{For the reverse bound, consider a piecewise smooth
curve from $\psi_t$ and write it as $s\mapsto\Psi(t,x,z(s))$ while it
remains in the chart. By the Gauss lemma, the radial component of its
velocity has magnitude $\bigl|\frac{\dd}{\dd s}|z(s)|\bigr|$ whenever
$z(s)\ne0$. Thus, almost everywhere,}
\[
 {
 \left|\frac{\dd}{\dd s}|z(s)|\right|
 \leq \left|\frac{\dd}{\dd s}\Psi(t,x,z(s))\right|_{g(x,\Psi(t,x,z(s)))}.}
\]
{Integration shows that a curve reaching $\Psi(t,x,z)$
inside $\Psi(t,x,B_{2r}(0))$ without leaving this set has length at
least $|z|$. A curve leaving the set must first reach the image of
$\partial B_{2r}(0)$, since the chart extends to $B_{3r}(0)$. Its length
up to that first exit is at least $2r$. The radial geodesic therefore
minimizes length from the center, and}
\begin{equation}\label{eq:distance-coordinate-identity}
 d_x\bigl(\Psi(t,x,z),\psi_t\bigr)=|z|.
\end{equation}
{Every point outside $\Psi(t,x,B_{2r}(0))$ is at distance
at least $2r$ from $\psi_t$ by the same exit argument. Together with
\eqref{eq:distance-coordinate-identity}, this proves
\eqref{eq:normal-ball-image} without requiring geodesic convexity
between arbitrary points of the ball.}
Moreover, for arbitrary $w\in\R^m$, {the Gauss lemma} and
\eqref{eq:chart-isometry} give
\begin{align*}
 w^{\top}\widetilde g(t,x,z)z
 &=g(x,\Psi(t,x,z))
   \bigl(\nabla_z\Psi(t,x,z)w,
         \nabla_z\Psi(t,x,z)z\bigr)\\
 &=g(x,\psi_t)
   \bigl(a(x,\psi_t)^{1/2}w,
         a(x,\psi_t)^{1/2}z\bigr)
 =w\cdot z.
\end{align*}
Since this holds for every $w$,
\begin{equation}\label{eq:gauss-metric-identity}
 \widetilde g(t,x,z)z=z.
\end{equation}
This identity uses the metric at $z$, with one argument in the radial
direction.  It holds throughout the normal chart and does not assert
that the full matrix $\widetilde g(t,x,z)$ equals
$\widetilde g(t,x,0)=I_m$.
This is the parameter-dependent version of the identities used in
\cite[Section~3.2.2, p.~318, equation~(1)]{Capitaine2000}.

\subsection{The pulled-back degenerate system}

More explicitly, the outer coordinate cylinder is
\[
 \left\{(t,x,\Psi(t,x,z)):
 0\leq t\leq T, |x-\phi_t|<2\delta, |z|<2r\right\},
\]
and the inner cylinder is obtained by replacing $2\delta,2r$ with
$\delta,r$.  Let $\tau$ be the first exit of $(t,X_t,Y_t)$ from the inner
cylinder, defined explicitly by
\begin{equation}\label{eq:inner-cylinder-exit-time}
 \tau:=\inf\left\{t\in[0,T]:
       |X_t-\phi_t|\geq\delta
       \ \text{or}\ d_{X_t}(Y_t,\psi_t)\geq r\right\},
 \qquad \inf\varnothing:=+\infty.
\end{equation}
This agrees with the cylinder definition by
\eqref{eq:normal-ball-image} and
\eqref{eq:distance-coordinate-identity}.  For $t<\tau$, set
\begin{equation*}
 Z_t:=\Theta(t,X_t,Y_t).
\end{equation*}
If $\tau\leq T$, the process $Z$ extends continuously to $\tau$, and
continuity implies
\begin{equation}\label{eq:reduction-exit-alternatives}
 |X_\tau-\phi_\tau|=\delta
 \quad\text{or}\quad |Z_\tau|=r.
\end{equation}
In particular, the exit time in \eqref{eq:inner-cylinder-exit-time}
is a stopping time.  Before $\tau$,
\begin{equation*}
 Y_t=\Psi(t,X_t,Z_t),
 \qquad Z_0=\Theta(0,x_0,y_0)=0.
\end{equation*}

We now apply It\^o's formula to
$Z_t^i=\Theta^i(t,X_t,Y_t)$.  The first equation in \eqref{eq:model} shows
that $X$ is absolutely continuous and hence has finite variation.
Consequently,
\[
 \dd[X^k,X^l]_t=0,
 \qquad
 \dd[X^k,Y^i]_t=0,
 \qquad
 \dd[Y^i,Y^j]_t
 =a^{ij}(X_t,Y_t)\,\dd t.
\]
Thus, with all derivatives of $\Theta$ evaluated at $(t,X_t,Y_t)$,
\begin{align*}
 \dd Z_t^k
={}&\partial_t\Theta^k\,\dd t
 +\partial_{x^n}\Theta^k\,\dd X_t^n
 +\partial_{y^i}\Theta^k\,\dd Y_t^i
 +\frac12\partial_{y^i}\partial_{y^j}\Theta^k
             \,\dd[Y^i,Y^j]_t\\
={}&\partial_{y^i}\Theta^k
       \sigma^i_l(X_t,Y_t)\,\dd W_t^l\\
 &+\left[
     \partial_t\Theta^k
    +v^n(X_t,Y_t)\partial_{x^n}\Theta^k
    +b^i(X_t,Y_t)\partial_{y^i}\Theta^k
    +\frac12a^{ij}(X_t,Y_t)
       \partial_{y^i}\partial_{y^j}\Theta^k
   \right]\dd t.
\end{align*}
Writing $\Psi=\Psi(t,x,z)$ only inside the following equations, define
\begin{equation}\label{eq:reduction-coefficients}
\begin{aligned}
 \widetilde v(t,x,z)
 &:=v(x,\Psi),\\
 \widetilde\sigma^k_l(t,x,z)
 &:=\partial_{y^i}\Theta^k(t,x,\Psi)
      \sigma^i_l(x,\Psi),\\
 \widetilde b^k(t,x,z)
 &:=\partial_t\Theta^k(t,x,\Psi)
   +v^n(x,\Psi)\partial_{x^n}\Theta^k(t,x,\Psi)\\
 &\quad
   +b^i(x,\Psi)
      \partial_{y^i}\Theta^k(t,x,\Psi)
   +\frac12a^{ij}(x,\Psi)
      \partial_{y^i}\partial_{y^j}\Theta^k(t,x,\Psi).
\end{aligned}
\end{equation}
Here $1\leq n\leq d$ and
$1\leq i,j,k,l\leq m$, with the upper--lower summation convention
stated in the Introduction.  {Thus, up to the exit time
$\tau$, the transformed process $(X,Z)$ satisfies}
\begin{equation}\label{eq:reduction-local-sde}
\left\{
\begin{aligned}
 \dd X_t
 &=\widetilde v(t,X_t,Z_t)\,\dd t,\\
 \dd Z_t
 &=\widetilde b(t,X_t,Z_t)\,\dd t
   +\widetilde\sigma(t,X_t,Z_t)\,\dd W_t.
\end{aligned}
\right.
\end{equation}
{Although \eqref{eq:model} is time-homogeneous, the
coefficients in \eqref{eq:reduction-local-sde} depend on time through
the moving chart centered at $\psi_t$. The horizontal reference
$\phi_t$ specifies the region in which we use this chart.}

\begin{remark}
{To recover \eqref{eq:model} from
\eqref{eq:reduction-local-sde}, we apply It\^o's formula to
$Y_t=\Psi(t,X_t,Z_t)$ up to time $\tau$. Put $y=\Psi(t,x,z)$ and write}
\[
 {
 \widetilde a
 :=\widetilde\sigma\widetilde\sigma^{\top}
 =\nabla_y\Theta\,a(x,y)(\nabla_y\Theta)^{\top}.}
\]
{Differentiating}
the second identity in \eqref{eq:chart-inverse-identities} gives
\begin{align}
 &\nabla_z\Psi\,\nabla_y\Theta=I_m,                                      \label{eq:inverse-first-derivatives}\\
 &\partial_t\Psi+\nabla_z\Psi\,\partial_t\Theta=0,
 \qquad
 \nabla_x\Psi+\nabla_z\Psi\,\nabla_x\Theta=0,                         \label{eq:inverse-time-base-derivatives}\\
 &\nabla_z\Psi\,\partial_{y^i}\partial_{y^j}\Theta
  +\partial_{z^k}\partial_{z^l}\Psi\,
    \partial_{y^i}\Theta^k
    \partial_{y^j}\Theta^l=0.                              \label{eq:inverse-second-derivatives}
\end{align}
All terms in these identities are evaluated at $(t,x,z)$ or
$(t,x,y)$ as appropriate.  The first identity and
\eqref{eq:reduction-coefficients} yield
\begin{equation}\label{eq:reverse-diffusion}
 \nabla_z\Psi\,\widetilde\sigma
 =\nabla_z\Psi\,\nabla_y\Theta\,\sigma(x,y)=\sigma(x,y).
\end{equation}
{Contracting \eqref{eq:inverse-second-derivatives}
with $\frac12a^{ij}(x,y)$ gives}
\begin{equation}\label{eq:inverse-second-cancellation}
 \frac12\nabla_z\Psi\,a^{ij}(x,y)
 \partial_{y^i}\partial_{y^j}\Theta
 =-\frac12a^{ij}(x,y)\partial_{y^i}\Theta^k
   \partial_{y^j}\Theta^l\partial_{z^k}\partial_{z^l}\Psi
 =-\frac12\widetilde a^{kl}\partial_{z^k}\partial_{z^l}\Psi.
\end{equation}
{Multiplying the expression for $\widetilde b$ in
\eqref{eq:reduction-coefficients} by $\nabla_z\Psi$ and using
\eqref{eq:inverse-first-derivatives}, \eqref{eq:inverse-time-base-derivatives}
and \eqref{eq:inverse-second-cancellation}, we obtain}
\begin{equation*}
 \nabla_z\Psi\,\widetilde b
 =-\partial_t\Psi-\nabla_x\Psi\,\widetilde v
   +b(x,y)
   -\frac12\widetilde a^{ij}
      \partial_{z^i}\partial_{z^j}\Psi.
\end{equation*}
Rearranging this identity gives
\begin{equation}\label{eq:reverse-drift}
 \partial_t\Psi
 +\nabla_x\Psi\,\widetilde v
 +\nabla_z\Psi\,\widetilde b
 +\frac12\widetilde a^{ij}
       \partial_{z^i}\partial_{z^j}\Psi
 =b(x,y){.}
\end{equation}
{The left-hand sides of \eqref{eq:reverse-diffusion}
and \eqref{eq:reverse-drift} are precisely the diffusion and drift
coefficients in It\^o's formula for $Y$. Since
$\widetilde v(t,X_t,Z_t)=v(X_t,Y_t)$, we recover both equations of \eqref{eq:model}.}
Hence \eqref{eq:model} and \eqref{eq:reduction-local-sde} are pathwise
equivalent up to the coordinate exit.
\end{remark}

Using \eqref{eq:pulled-metric},
\eqref{eq:inverse-first-derivatives}, and $a=g^{-1}$, we obtain directly
\begin{equation*}
 \widetilde g(t,x,z)^{-1}
 =(\nabla_z\Psi)^{-1}a(x,y)(\nabla_z\Psi)^{-\top}=\nabla_y\Theta\,a(x,y)\nabla_y\Theta^{\top}
 =\widetilde a(t,x,z).
\end{equation*}
At $z=0$, \eqref{eq:inverse-centre-derivatives} gives
\begin{equation}\label{eq:centre-orthogonal-diffusion}
 \widetilde\sigma(t,x,0)
 =a(x,\psi_t)^{-1/2}\sigma(x,\psi_t),
 \qquad
 \widetilde a(t,x,0) = \widetilde\sigma(t,x,0)
 \widetilde\sigma(t,x,0)^{\top}=I_m.
\end{equation}
For every $1\leq k\leq m$, differentiating
$\widetilde a\widetilde g=I_m$ gives
\(
 \partial_{z^k}\widetilde a
 =-\widetilde a(\partial_{z^k}\widetilde g)\widetilde a.
\)
Equation \eqref{eq:normal-centre-metric-derivatives} therefore implies
\begin{equation}\label{eq:centre-covariance-derivatives}
 \nabla_z\widetilde a(t,x,0)=0.
\end{equation}
Finally, multiplying \eqref{eq:gauss-metric-identity} by
$\widetilde a=\widetilde g^{-1}$ gives
\begin{equation}\label{eq:reduction-gauss-identities}
 \widetilde a(t,x,z)z=z.
\end{equation}
These identities are used in the small-ball expansion below.

\subsection{Localization and exact equality of the tube events}

The coefficients in \eqref{eq:reduction-coefficients} are smooth on the
outer cylinder.  We choose one global extension for use throughout the
rest of the paper.  

To justify the uniform bound below, first choose a
smaller parameter cylinder whose closure lies in the original smooth
chart domain.  This closure is compact because $t\in[0,T]$ and
$\phi$ is continuous.  Smoothness of $\widetilde\sigma$ therefore gives
a finite constant $M_\sigma\geq1$ bounding its $x$- and $z$-derivatives
there, uniformly in $t$.  Integrating along the straight segment from
$(\phi_t,0)$ to $(x,z)$ yields
\[
 \bigl\|\widetilde\sigma(t,x,z)
       -\widetilde\sigma(t,\phi_t,0)\bigr\|_{\mathrm{op}}
 \leq M_\sigma\bigl(|x-\phi_t|+|z|\bigr).
\]
Now decrease $\delta,r$ so that the new outer cylinder lies in this
compact cylinder and $2M_\sigma(\delta+r)<1/2$.
{Henceforth both cylinders and the exit time $\tau$
in \eqref{eq:inner-cylinder-exit-time} use these reduced radii.
We identify the cylinders in $(t,x,z)$ coordinates with their images
under $(t,x,z)\mapsto(t,x,\Psi(t,x,z))$.} It follows that
\begin{equation*}
 \bigl\|\widetilde\sigma(t,x,z)-\widetilde\sigma(t,\phi_t,0)\bigr\|_{\mathrm{op}}<\frac12
\end{equation*}
on the outer cylinder.  Let $\kappa(t,x,z)$ be a smooth cutoff with
$0\leq\kappa\leq1$, equal to one on the closed inner cylinder and supported
in the outer cylinder, and define
\begin{align*}
 \overline v(t,x,z)
 &:=\dot\phi_t+\kappa(t,x,z)
   \bigl[\widetilde v(t,x,z)-\dot\phi_t\bigr],\\
 \overline\sigma(t,x,z)
 &:=\widetilde\sigma(t,\phi_t,0)
   +\kappa(t,x,z)
    \bigl[\widetilde\sigma(t,x,z)
          -\widetilde\sigma(t,\phi_t,0)\bigr],\\
 \overline b(t,x,z)
 &:=\widetilde b(t,\phi_t,0)
   +\kappa(t,x,z)
    \bigl[\widetilde b(t,x,z)-\widetilde b(t,\phi_t,0)\bigr].
\end{align*}
Each cutoff product is extended by zero outside the outer cylinder.
The barred coefficients denote these global extensions; the tilded
coefficients continue to denote the local fields.  The extensions are bounded
and globally Lipschitz in $(x,z)$, uniformly in $t$, and they agree with
\eqref{eq:reduction-coefficients} on the inner cylinder.  In particular,
$\overline\sigma(t,\phi_t,0)=\widetilde\sigma(t,\phi_t,0)$.
On the outer cylinder, the definition of the extension gives
\[
 \|\overline\sigma(t,x,z)
       -\widetilde\sigma(t,\phi_t,0)\|_{\mathrm{op}}
 \leq\kappa(t,x,z)
       \|\widetilde\sigma(t,x,z)
          -\widetilde\sigma(t,\phi_t,0)\|_{\mathrm{op}}<\frac12.
\]
Outside the outer cylinder, the difference on the left is zero, so
the same uniform bound holds everywhere.  For $w\in\R^m$, this
inequality and the orthogonality in
\eqref{eq:centre-orthogonal-diffusion} imply
\begin{align}
 |\overline\sigma(t,x,z)w|
 &\geq |\widetilde\sigma(t,\phi_t,0)w|
  -|[\overline\sigma(t,x,z)
  -\widetilde\sigma(t,\phi_t,0)]w| \geq\frac12|w|.
 \label{eq:extended-diffusion-lower-bound}
\end{align}
Define the extended covariance by
\begin{equation}\label{eq:extended-covariance}
 \overline a(t,x,z)
 :=\overline\sigma(t,x,z)\overline\sigma(t,x,z)^{\top}.
\end{equation}
By \eqref{eq:extended-diffusion-lower-bound}, the smallest singular
value of the square matrix $\overline\sigma(t,x,z)$ is at least $1/2$.
Transposition preserves singular values, so
\begin{equation*}
 w^{\top}\overline a(t,x,z)w
 =|\overline\sigma(t,x,z)^{\top}w|^2
 \geq\frac14|w|^2,
 \qquad w\in\R^m.
\end{equation*}
Thus the extension remains uniformly non-degenerate in the $z$-variable.
On the inner cylinder, $\overline a=\widetilde a$; in particular,
\eqref{eq:centre-orthogonal-diffusion},
\eqref{eq:centre-covariance-derivatives}, and
\eqref{eq:reduction-gauss-identities} give its center value, vanishing
first $z$-derivatives at the center, and radial identity there.
The global system
\begin{equation}\label{eq:reduction-global-sde}
\left\{
\begin{aligned}
 \dd X_t&=\overline v(t,X_t,Z_t)\,\dd t,\\
 \dd Z_t&=\overline b(t,X_t,Z_t)\,\dd t
  +\overline\sigma(t,X_t,Z_t)\,\dd W_t,
 \qquad (X_0,Z_0)=(x_0,0),
\end{aligned}
\right.
\end{equation}
therefore has a unique global strong solution, again denoted by $(X,Z)$.

\begin{remark}[Localization convention]\label{rem:reduction-localization}
The identity $Z=\Theta(t,X,Y)$ is initially defined only before $\tau$.
The same notation denotes the solution of \eqref{eq:reduction-global-sde}.
Because the local and extended coefficients agree on the inner cylinder,
pathwise uniqueness and the equivalence proved in
\eqref{eq:reverse-diffusion}--\eqref{eq:reverse-drift} identify the two
processes up to their common coordinate exit.  After that time the extended
$X$ is auxiliary and need not equal the first component of the original
system.  Lemma~\ref{prop:euclidean-tube-reduction} shows that this
exit cannot occur on the small-ball events considered below; their
probabilities are therefore independent of the chosen extension.  This is
not a dimension reduction: the variable $X$ remains in
\eqref{eq:reduction-global-sde}.
\end{remark}

\begin{lemma}[Control of the horizontal equation]\label{lem:horizontal-control}
For each $\omega\in C_0([0,T];\R^m)$, the equation
\begin{equation}\label{eq:horizontal-ODE}
 \dot \gamma_t=\overline v(t,\gamma_t,\omega_t),
 \qquad \gamma_0=x_0,
\end{equation}
has a unique solution on $[0,T]$.  There are constants $C,M>0$,
independent of $\omega$, such that, for every $t\in[0,T]$,
\begin{equation}\label{eq:horizontal-control}
 \norm{\gamma-\phi}_t\leq C\norm{\omega}_t,
\end{equation}
and
\[
 |\dot\gamma_t|\leq M,
 \qquad |\gamma_t|\leq |x_0|+Mt.
\]
\end{lemma}

\begin{proof}
The extension $\overline v$ is bounded and globally Lipschitz in $(x,z)$,
uniformly in $t$.  Let $M$ bound $|\overline v|$, and let $L\geq1$ be a
Lipschitz constant.  Global existence and uniqueness for
\eqref{eq:horizontal-ODE} follow from these properties.  Admissibility and
the center identity for $\Psi$ give
\[
 \overline v(t,\phi_t,0)
 =v(\phi_t,\psi_t)=\dot\phi_t.
\]
Consequently,
\[
 |\gamma_u-\phi_u|
 \leq L\int_0^u\bigl(|\gamma_s-\phi_s|+|\omega_s|\bigr)\,\dd s.
\]
For $u\leq t$, taking the supremum and applying Gronwall's inequality
gives \eqref{eq:horizontal-control} with $C=LT e^{LT}$.
The bound $|\dot\gamma_t|=|\overline v(t,\gamma_t,\omega_t)|\leq M$
follows directly from the ODE; integration gives
$|\gamma_t|\leq|x_0|+Mt$.

\end{proof}

In particular, these horizontal paths are absolutely continuous and
take values in a fixed compact subset of $\R^d$.
These estimates concern the globally extended coefficient $\overline v$
and therefore hold without stopping.  

For the local transformed system
\eqref{eq:reduction-local-sde}, since the local and extended horizontal
coefficients agree up to $\tau$, they give the stopped estimate
\begin{equation}\label{eq:horizontal-stopped-control}
 \norm{X-\phi}_{t\wedge\tau}
 \leq C\norm{Z}_{t\wedge\tau},
 \qquad 0\leq t\leq T,
\end{equation}
where $\tau$ is the coordinate exit time defined in
\eqref{eq:inner-cylinder-exit-time}. The same argument applies pathwise on every initial subinterval,
including $[0,t\wedge\tau]$. The same bound holds for the global
system \eqref{eq:reduction-global-sde} stopped at that exit.

\begin{lemma}[Reduction of the tube event]
\label{prop:euclidean-tube-reduction}
There exists $\varepsilon_0>0$ such that, for
$0<\varepsilon<\varepsilon_0$,
\begin{equation}\label{eq:euclidean-tube-event}
 \mathcal T_\varepsilon(\psi)
 =\left\{\norm{Z}_T<\varepsilon\right\}
 \quad\text{almost surely}.
\end{equation}
\end{lemma}

\begin{proof}
Let $C$ be the constant in Lemma~\ref{lem:horizontal-control} and choose
\begin{equation}\label{eq:epsilon-localization-choice}
 0<\varepsilon_0<\min\{r,\delta/C\}.
\end{equation}
Suppose first that $\mathcal T_\varepsilon(\psi)$ occurs.  Before the
coordinate exit, \eqref{eq:distance-coordinate-identity} gives
\begin{equation}\label{eq:tube-implies-Z-before-exit}
 |Z_t|=d_{X_t}(Y_t,\psi_t)<\varepsilon,
 \qquad t<\tau.
\end{equation}
The stopped estimate \eqref{eq:horizontal-stopped-control} then gives
\[
 \norm{X-\phi}_{t\wedge\tau}\leq C\varepsilon.
\]
{If $\tau\leq T$, continuity gives}
\[
 {|X_\tau-\phi_\tau|\leq C\varepsilon<\delta,
 \qquad |Z_\tau|\leq\varepsilon<r.}
\]
{This rules out both alternatives in
\eqref{eq:reduction-exit-alternatives}. Thus $\tau>T$, and}
\eqref{eq:tube-implies-Z-before-exit} holds on $[0,T]$. Therefore
\[
 \mathcal T_\varepsilon(\psi)
 \subseteq\left\{\norm{Z}_T<\varepsilon\right\}.
\]

Conversely, suppose that the global solution of
\eqref{eq:reduction-global-sde} satisfies
$\norm{Z}_T<\varepsilon$.  Apply
\eqref{eq:horizontal-stopped-control}, with $\gamma=X$ and $\omega=Z$
in Lemma~\ref{lem:horizontal-control}, up to the first exit from the
inner cylinder.
At such an exit, the horizontal boundary is impossible because
\[
 \norm{X-\phi}_{T\wedge\tau}
 \leq C\varepsilon<C\varepsilon_0<\delta,
\]
and the vertical boundary is impossible because
$\norm{Z}_T<\varepsilon<r$.  Thus $\tau>T$.  By pathwise
uniqueness and Remark~\ref{rem:reduction-localization}, the extended process
then coincides on $[0,T]$ with the normal-coordinate transform of the
original solution.  Using \eqref{eq:distance-coordinate-identity} once more,
\[
 \norm{d_{X_\cdot}(Y_\cdot,\psi_\cdot)}_T
 =\norm{Z}_T<\varepsilon.
\]
This proves the reverse inclusion and hence
\eqref{eq:euclidean-tube-event}.
\end{proof}

Let $P_Z:=\Prob\circ Z^{-1}$ be the law of the vertical component of
\eqref{eq:reduction-global-sde} on $C_0([0,T];\R^m)$, equipped with its
Borel $\sigma$-field, and define
\begin{equation*}
 \mathcal B_\varepsilon
 :=\{\omega\in C_0([0,T];\R^m):\norm{\omega}_T<\varepsilon\}.
\end{equation*}
Lemma~\ref{prop:euclidean-tube-reduction} yields the exact identity
\begin{equation}\label{eq:intrinsic-Z-tube}
 \Prob\bigl(\cT_\varepsilon(\psi)\bigr)
 =\Prob\bigl(\norm{Z}_T<\varepsilon\bigr)
 =P_Z(\mathcal B_\varepsilon),
 \qquad 0<\varepsilon<\varepsilon_0.
\end{equation}

\section{Small-ball expansion for the transformed system}
\label{sec:small-ball}

Fix $(\phi,\psi)\in\cA$.  We compute the small-ball probability of the
$Z$-component of \eqref{eq:reduction-global-sde} directly.  A joint Hara
reference system retains the horizontal ODE and replaces only the
vertical drift.  Its radial process supplies the Brownian small-ball
factor, while a conditional Girsanov estimate identifies the exponent
up to an $O_{\phi,\psi}(\varepsilon)$ error.  This is the normal-coordinate
method of \cite[Section~3.2.2, pp.~318--319]{Capitaine2000}, with the
random horizontal component as the finite-variation parameter.
A comparison with the frozen equation follows as a corollary.

\subsection{A conditional Hara estimate}

Throughout this section, the barred coefficients are the fixed global
extensions from Section~\ref{sec:euclidean-reduction}; in particular,
$\overline a$ is defined by \eqref{eq:extended-covariance}.  Define the
Hara reference drift by
\begin{equation}\label{eq:Hara-drift-global}
 \mathfrak h^i(t,x,z)
 :=\frac12\partial_{z^j}\overline a^{ij}(t,x,z).
\end{equation}
{This choice fixes the drift of the squared radius: on the
inner cylinder, taking the $z$-divergence of $\overline a z=z$ gives
$2z\cdot\mathfrak h+\Tr\overline a=m$; see \eqref{eq:Hara-trace-identity}.}
Recall the Brownian small-ball factor $p_m$ from
\eqref{eq:Brownian-small-ball-probability}.
The following estimate applies to the reference system obtained by
replacing $\overline b$ in \eqref{eq:reduction-global-sde} with
$\mathfrak h$.

\begin{lemma}[Conditional Hara estimate]\label{lem:line-integral}
Fix $0<\varepsilon<\varepsilon_0$, with $\varepsilon_0$ as in
\eqref{eq:epsilon-localization-choice}. 
Consider the coupled
reference system
\begin{equation}\label{eq:joint-Hara-system}
\begin{aligned}
 \dd\gamma_t&=\overline v(t,\gamma_t,V_t)\,\dd t,
 &\gamma_0&=x_0,\\
 \dd V_t&=\overline\sigma(t,\gamma_t,V_t)\,\dd W_t
          +\mathfrak h(t,\gamma_t,V_t)\,\dd t,
 &V_0&=0,
 \qquad {0\leq t\leq T\wedge\tau_\varepsilon.}
\end{aligned}
\end{equation}
{Here the first hitting time is}
\[
 \tau_\varepsilon:=\inf\{t\in[0,T]:|V_t|=\varepsilon\},
 \qquad {\inf\varnothing:=+\infty.}
\]
{If $\tau_\varepsilon\leq T$, keep $V$ constant from
$\tau_\varepsilon$ onwards and continue the horizontal ODE with this
stopped input until $T$.}  Alternatively,
take $\gamma_t=\phi_t$ and solve only the vertical equation, with the
same stopping convention.  In either case, the following conclusions hold.
\begin{enumerate}
\item[(i)] {The process $(|V_t|^2)_{0\leq t\leq T}$ has
the law of a squared Bessel process of dimension $m$ started at zero
and stopped when it first reaches the level $\varepsilon^2$.  In particular,}
\[
 \Prob(\{\norm{V}_T<\varepsilon\}){=\Prob(\tau_\varepsilon>T)}=p_m(\varepsilon)>0.
\]

\item[(ii)] Let $\alpha_i(t,x,z)\dd z^i$ be a smooth one-form on a
neighborhood of the closed inner cylinder in the $(t,x,z)$ coordinates.
There are deterministic constants $C_1,C_2<\infty$, depending
only on the fixed coefficients, $(\phi,\psi)$, the localization cylinder,
$T$, and the required derivatives of $\alpha$, such that, for every
$c\in\R$,
\begin{equation}\label{eq:Hara-conditional}
 e^{-|c|C_1\varepsilon}
 \leq
 \E\left[
  \exp\left\{c\int_0^T\alpha(t,\gamma_t,V_t)\circ\dd V_t\right\}
  \,\middle|\,\{\norm{V}_T<\varepsilon\}\right]
 \leq e^{|c|C_1\varepsilon+c^2C_2\varepsilon^2/2}.
\end{equation}
For fixed $c$, the conditional expectation is therefore
$\exp\{O_{\phi,\psi,\alpha,c}(\varepsilon)\}=1+O_{\phi,\psi,\alpha,c}(\varepsilon)$.
\end{enumerate}
\end{lemma}

The proof is given in Appendix~\ref{app:Hara-estimate}.

\subsection{The exact small-ball expansion}

Using the Hara drift \eqref{eq:Hara-drift-global}, define
\begin{equation}\label{coef-theta}
 \theta(t,x,z)
 :=\overline a(t,x,z)^{-1}
    \bigl[\overline b(t,x,z)-\mathfrak h(t,x,z)\bigr],    
\end{equation}
and
\begin{equation}\label{eq:center-potential}
 {J(t,x,z):=\theta\cdot\mathfrak h
 +\tfrac12\overline a^{ki}\partial_{z^k}\theta_i
 +\tfrac12\theta^{\top}\overline a\theta.}
\end{equation}
{All coefficients on the right of \eqref{eq:center-potential} are evaluated at $(t,x,z)$.}


\begin{lemma}[Small-ball expansion for the transformed system]
\label{prop:exact-small-ball}
For every admissible path $(\phi,\psi)\in\cA$, the law $P_Z$ of the
$Z$-component of \eqref{eq:reduction-global-sde} satisfies
\begin{equation}\label{eq:exact-small-ball}
 P_Z(\mathcal B_\varepsilon)
 =p_m(\varepsilon)
   \exp\left\{-\int_0^TJ(t,\phi_t,0)\,\dd t
              +O_{\phi,\psi}(\varepsilon)\right\},
 \qquad \varepsilon\downarrow0.
\end{equation}
The remainder is bounded in absolute value by
$C_{\phi,\psi}\varepsilon$ for deterministic constants
$C_{\phi,\psi}<\infty$ and $\varepsilon_{\phi,\psi}>0$, whenever
$0<\varepsilon<\varepsilon_{\phi,\psi}$.
\end{lemma}

\begin{proof}
Fix $0<\varepsilon<\varepsilon_0$ and take the coupled reference process
$(\gamma,V)$ in \eqref{eq:joint-Hara-system}, with the stopping convention
of Lemma~\ref{lem:line-integral}.  We work on the filtered probability
space of that lemma, under $\Prob$.
{Only $V$ is stopped at $\tau_\varepsilon$; $\gamma$
solves the horizontal ODE throughout $[0,T]$.}
The horizontal bound \eqref{eq:exact-parameter} and radial identity
\eqref{eq:joint-Hara-Gauss}, established in Appendix~\ref{app:Hara-estimate},
therefore hold under $\Prob$.
Lemma~\ref{lem:line-integral}\textup{(i)} gives
\begin{equation}\label{eq:exact-Hara-survival}
 \Prob(\{\norm{V}_T<\varepsilon\})=p_m(\varepsilon)>0.
\end{equation}

Under $\Prob$, the vertical local martingale
\begin{equation*}
 M_t:=V_t-\int_0^{t\wedge{\tau_\varepsilon}}
\mathfrak h(s,\gamma_s,V_s)\,\dd s
\end{equation*}
{has the following quadratic covariations:}
\begin{equation*}
 [M^k,M^l]_t
 =\int_0^{t\wedge{\tau_\varepsilon}}
          \overline a^{kl}(s,\gamma_s,V_s)\,\dd s.
\end{equation*}
The bounded extensions and uniform ellipticity imply
\[
 \theta(t,\gamma_t,V_t)^{\top}
 \overline a(t,\gamma_t,V_t)\theta(t,\gamma_t,V_t)\leq C.
\]
Consequently Novikov's condition holds, and the terminal stochastic
exponential
\begin{equation*}
 \Lambda_\varepsilon
 :=\mathcal E\left(\int_0^\cdot
\theta_i(t,\gamma_t,V_t)\,\dd M_t^i\right)_T
\end{equation*}
has expectation one under $\Prob$.  Under $\Lambda_\varepsilon\dd \Prob$,
Girsanov's theorem makes
\[
 \widetilde M_t
 :=M_t-\int_0^{t\wedge{\tau_\varepsilon}}
      \overline a(s,\gamma_s,V_s)\theta(s,\gamma_s,V_s)\,\dd s
\]
a local martingale with the same {quadratic covariations}.  Since
$\mathfrak h+\overline a\theta=\overline b$, the joint process now satisfies
\[
 \dd \gamma_t=\overline v(t,\gamma_t,V_t)\,\dd t,
 \qquad
 \dd V_t=\overline b(t,\gamma_t,V_t)\,\dd t+\dd\widetilde M_t,
 \qquad {t\leq T\wedge\tau_\varepsilon.}
\]
The horizontal ODE remains a pathwise identity under the change of
measure.  Hence $(\gamma_{\cdot\wedge{\tau_\varepsilon}},V)$ solves the stopped
martingale problem of \eqref{eq:reduction-global-sde}.  Weak uniqueness, which follows from
the global Lipschitz well-posedness of that system, identifies the law
of the stopped $V$ with the stopped $Z$-law. To pass from the stopped laws to the original small-ball
event, let
$\tau_\varepsilon^Z:=\inf\{t\in[0,T]:|Z_t|=\varepsilon\}$, with
$\inf\varnothing=+\infty$.  Continuity gives
\[
 \{\norm{Z}_T<\varepsilon\}
 =\{\norm{Z_{\cdot\wedge\tau_\varepsilon^Z}}_T<\varepsilon\}.
\]
Indeed, if $\tau_\varepsilon^Z\leq T$, the stopped
path has supremum norm exactly $\varepsilon$; otherwise it agrees with
$Z$ on $[0,T]$.  The same observation applies to $V$.  The stopped-law
identification and \eqref{eq:exact-Hara-survival} therefore give
\begin{equation}\label{eq:exact-factorization}
 P_Z(\mathcal B_\varepsilon)
 =\E[\Lambda_\varepsilon\mathbf1_{\{\norm{V}_T<\varepsilon\}}]
 =p_m(\varepsilon)
    \E[\Lambda_\varepsilon\mid \{\norm{V}_T<\varepsilon\}].
\end{equation}

{On $\{\norm{V}_T<\varepsilon\}=\{\tau_\varepsilon>T\}$,
expanding the stochastic exponential gives}
\[
 {\log\Lambda_\varepsilon
 =\int_0^T\theta_i\,\dd V_t^i
 -\int_0^T\left(\theta\cdot\mathfrak h
                 +\frac12\theta^\top\overline a\theta\right)\dd t,}
\]
{where the coefficients are evaluated at $(t,\gamma_t,V_t)$.
Since $\gamma$ has finite variation, $[\gamma,V]=0$, so on this event}
\[
 {\dd[\theta_i(\cdot,\gamma,V),V^i]_t
 =\partial_{z^k}\theta_i\,\dd[V^k,V^i]_t
 =\overline a^{ki}\partial_{z^k}\theta_i\,\dd t.}
\]
{Subtracting half this covariation from the Stratonovich
integral recovers the It\^o integral.  Thus \eqref{eq:center-potential} gives}
\begin{equation}\label{eq:exact-Stratonovich}
 \log\Lambda_\varepsilon
 =\Xi-\int_0^TJ(t,\gamma_t,V_t)\,\dd t,
 \qquad
 \Xi:=\int_0^T\theta_i(t,\gamma_t,V_t)\circ\dd V_t^i.
\end{equation}

The smooth extensions and uniform ellipticity bound the derivatives of
$J$ on the fixed localized cylinder.  The mean-value theorem
therefore yields, for $|x-\phi_t|<\delta$ and $|z|<r$,
\[
 |J(t,x,z)-J(t,\phi_t,0)|
 \leq C\bigl(|x-\phi_t|+|z|\bigr).
\]
Together with \eqref{eq:exact-parameter}, this gives, on $\{\norm{V}_T<\varepsilon\}$,
\begin{equation}\label{eq:exact-potential-comparison}
 \norm{J(\cdot,\gamma_\cdot,V_\cdot)
       -J(\cdot,\phi_\cdot,0)}_T
 \leq C\varepsilon.
\end{equation}
The same smoothness and ellipticity bounds apply to the one-form
$\theta_i(t,x,z)\dd z^i$.  Applying Lemma~\ref{lem:line-integral}\textup{(ii)}
to the coupled reference process with $\alpha_i=\theta_i$ and $c=1$ thus gives
\begin{equation}\label{eq:exact-line-integral}
 e^{-C\varepsilon}
 \leq\E[e^{\Xi}\mid \{\norm{V}_T<\varepsilon\}]
 \leq e^{C\varepsilon+C\varepsilon^2}.
\end{equation}
By \eqref{eq:exact-Stratonovich} and
\eqref{eq:exact-potential-comparison}, on $\{\norm{V}_T<\varepsilon\}$,
\[
 e^{-CT\varepsilon}e^{\Xi}
 \leq\Lambda_\varepsilon
       \exp\left\{\int_0^TJ(t,\phi_t,0)\,\dd t\right\}
 \leq e^{CT\varepsilon}e^{\Xi}.
\]
Taking conditional expectations and using \eqref{eq:exact-line-integral}
therefore proves
\begin{equation*}
 \E[\Lambda_\varepsilon\mid \{\norm{V}_T<\varepsilon\}]
 =\exp\left\{-\int_0^TJ(t,\phi_t,0)\,\dd t
               +O_{\phi,\psi}(\varepsilon)\right\}.
\end{equation*}
Substitution into
\eqref{eq:exact-factorization} proves \eqref{eq:exact-small-ball}.
\end{proof}

\subsection{A consequence: comparison with the frozen equation}

{For comparison, freeze only the horizontal argument:
replace $X_t$ by $\phi_t$ in both the drift and the diffusion coefficient
of the vertical equation in \eqref{eq:reduction-global-sde}.  This gives}
\begin{equation*}
 \dd\bar Z_t=\overline b(t,\phi_t,\bar Z_t)\,\dd t
     +\overline\sigma(t,\phi_t,\bar Z_t)\,\dd W_t,
 \qquad \bar Z_0=0.
\end{equation*}
The extensions fixed in Section~\ref{sec:euclidean-reduction} make this
equation globally strongly well posed.  Denote its law on
$C_0([0,T];\R^m)$ by $P_0$.

\begin{corollary}[Comparison with the frozen equation]
For every $(\phi,\psi)\in\cA$,
\begin{equation}\label{eq:frozen-center-expansion}
 P_0(\mathcal B_\varepsilon)
 =p_m(\varepsilon)
   \exp\left\{-\int_0^TJ(t,\phi_t,0)\,\dd t
              +O_{\phi,\psi}(\varepsilon)\right\}.
\end{equation}
Consequently, for all sufficiently small $\varepsilon$,
\begin{equation}\label{eq:freezing-result}
 \left|\log\frac{P_Z(\mathcal B_\varepsilon)}
                       {P_0(\mathcal B_\varepsilon)}\right|
 \leq C_{\phi,\psi}\varepsilon.
\end{equation}
\end{corollary}

\begin{proof}
Use the frozen reference process of Lemma~\ref{lem:line-integral}
under $\Prob$, with $\gamma=\phi$ and the same stopping convention.
Part~\textup{(i)} of the lemma gives
$\Prob(\{\norm{V}_T<\varepsilon\})=p_m(\varepsilon)$.
{Let $\Lambda_\varepsilon^0$ be the stochastic exponential
at time $T$ from the proof of Lemma~\ref{prop:exact-small-ball}, with
$\gamma$ replaced by $\phi$ in both $M$ and the integrand $\theta$.}
The same boundedness and ellipticity estimates verify Novikov's condition.
Under $\Lambda_\varepsilon^0\,\dd\Prob$, the vertical drift becomes
$\overline b(t,\phi_t,V_t)$; weak uniqueness identifies the resulting
law with the stopped version of $P_0$.  {On
$\{\norm{V}_T<\varepsilon\}$, the same conversion as in
\eqref{eq:exact-Stratonovich} gives}
\[
 \log\Lambda_\varepsilon^0
 =\int_0^T\theta_i(t,\phi_t,V_t)\circ\dd V_t^i
  -\int_0^TJ(t,\phi_t,V_t)\,\dd t.
\]
Lemma~\ref{lem:line-integral}\textup{(ii)}, applied with
$\alpha_i=\theta_i$, $\gamma=\phi$, and $c=1$, and the smoothness bound for
$J$ therefore give
\[
 \E[\Lambda_\varepsilon^0\mid \{\norm{V}_T<\varepsilon\}]
 =\exp\left\{-\int_0^TJ(t,\phi_t,0)\,\dd t
                +O_{\phi,\psi}(\varepsilon)\right\}.
\]
Multiplication by $\Prob(\{\norm{V}_T<\varepsilon\})$ proves
\eqref{eq:frozen-center-expansion}.  Comparing it with
\eqref{eq:exact-small-ball} cancels both the Brownian factor and the
center exponent, proving \eqref{eq:freezing-result}.
\end{proof}

The proof of the main theorem uses the exact expansion
\eqref{eq:exact-small-ball}; the frozen comparison is an additional
consequence of the same conditional estimate.

\section{Proof of the current-metric OM formula}
\label{sec:proof-current-metric}

We first identify the center weight in the exact small-ball expansion
with the coordinate Lagrangian, then combine this identification with
the tube reduction to prove Theorem~\ref{thm:main}.

\subsection{Geometric identification of the center weight}
\label{subsec:geometric-identification}

{The exact expansion \eqref{eq:exact-small-ball} was obtained
with the horizontal ODE intact.  To evaluate $J(t,\phi_t,0)$, we now
restrict the coefficients to $x=\phi_t$ and differentiate in $z$.
This is a calculation of the center weight, not a replacement of $P_Z$
by the frozen law $P_0$.  We write}
\[
 \overline\sigma(t,z):=\overline\sigma(t,\phi_t,z),\qquad
 \overline b(t,z):=\overline b(t,\phi_t,z),\qquad
 \overline a(t,z):=\overline\sigma(t,z)\overline\sigma(t,z)^{\top}.
\]
The restriction $\mathfrak h(t,z):=\mathfrak h(t,\phi_t,z)$ of the Hara
drift \eqref{eq:Hara-drift-global} to the reference horizontal path is given by
\begin{equation}\label{eq:Hara-drift}
 \mathfrak h^i(t,z)=\frac12\partial_{z^j}\overline a^{ij}(t,z).
\end{equation}
Set
\[
 \Psi_t(z):=\Psi(t,\phi_t,z),\qquad
 e_i(t):=\partial_{z^i}\Psi_t(0).
\]
{The vertical metric on the fiber over $\phi_t$ is}
\begin{equation}\label{eq:base-fiber-metric}
 g_t(y):=g(\phi_t,y).
\end{equation}
{By \eqref{eq:reduction-chart}, the frame $(e_i(t))_{i=1}^m$
is orthonormal for $g_t(\psi_t)$.  On $|z|<r$, the matrix of the
pullback metric and its inverse are}
\[
 {g(t,z):=(\Psi_t^*g_t)(z)=(g_{ij}(t,z)),
 \qquad g(t,z)^{-1}=\overline a(t,z)=(\overline a^{ij}(t,z)).}
\]
{Differentiating \eqref{eq:base-fiber-metric} at fixed $y$
and using admissibility gives}
\begin{equation}\label{eq:gt}
 \dot g_t(y)
 :=\dot\phi_t^i\partial_{x^i}g(\phi_t,y)
 =v^i(\phi_t,\psi_t)\partial_{x^i}g(\phi_t,y).
\end{equation}
The metric trace of this derivative is defined by
\[
 \Tr_{g_t}\dot g_t(y)
 :=\Tr\bigl(g_t(y)^{-1}\dot g_t(y)\bigr),
 \qquad y\in\R^m.
\]
We write $\divv_{g_t}$ for the vertical divergence associated with $g_t$;
at the horizontal position $\phi_t$ this is the operator denoted by $\divv_V$ in
Section~\ref{sec:model}.

We first record the normal-coordinate expansions used in the
geometric identification.

\begin{lemma}[Uniform normal-coordinate expansion]
\label{lem:normal-Taylor}
Let $R(t)$ and $\Ric(t)$ denote the curvature and Ricci
tensors of $g_t$ at $\psi_t$ in the frame $e_i(t)$. Then, as $z\to0$,
\begin{align}
 g_{ij}(t,z)
 &=\delta_{ij}
   -\frac13R_{ikjl}(t)z^kz^l+O(|z|^3),
 \label{eq:metric-Taylor}\\
 \overline a^{ij}(t,z)
 &=\delta^{ij}
   +\frac13R^i{}_{k}{}^j{}_{l}(t)z^kz^l+O(|z|^3),
 \label{eq:inverse-metric-Taylor}\\
 \sqrt{\det g(t,z)}
 &=1-\frac16\Ric_{kl}(t)z^kz^l+O(|z|^3).
 \label{eq:volume-Taylor}
\end{align}
In particular, the Hara drift \eqref{eq:Hara-drift} satisfies
\begin{equation}\label{eq:Hara-drift-Taylor}
 \mathfrak h^i(t,z)
 =-\frac16\Ric^i{}_l(t)z^l+O(|z|^2).
\end{equation}
The expansions remain valid after one differentiation, with the
corresponding differentiated remainders; e.g.,
$\nabla_zO(|z|^3)=O(|z|^2)$ and $\nabla_zO(|z|^2)=O(|z|)$.
All remainders are uniform for $t\in[0,T]$.
\end{lemma}

The proof is given in Appendix~\ref{app:normal-jets}.
To state the required drift identities, define
\begin{equation}\label{eq:delta-definition}
 \eta(t,z):=\overline b(t,z)-\mathfrak h(t,z).
\end{equation}

\begin{lemma}[Center jets of the pulled-back drift]
\label{lem:trace-drift}
At the center of the moving normal coordinates,
\begin{align}
 \eta^i(t,0)
 &=g_t\bigl(\mathfrak b(\phi_t,\psi_t)-\dot\psi_t,e_i(t)\bigr),
 \label{eq:delta-zero}\\
 \Tr \nabla_z\eta(t,0)
 &=\divv_{g_t}\mathfrak b(\phi_t,\psi_t)
   +\frac12\Tr_{g_t}\dot g_t(\psi_t)
   -\frac16R_V(\phi_t,\psi_t).
 \label{eq:delta-trace}
\end{align}
\end{lemma}

The proof is given in Appendix~\ref{app:drift-jets}.
Together with the normal-coordinate expansions in
Lemma~\ref{lem:normal-Taylor}, these center identities yield the
following identification.

\begin{lemma}[Geometric identification of the center weight]
\label{prop:centre-weight}
For every admissible path $(\phi,\psi)\in\cA$, the weight defined by
\eqref{eq:center-potential} satisfies
\begin{equation}\label{eq:centre-weight-identification}
 J(t,\phi_t,0)=L(\phi_t,\psi_t;\dot\psi_t),
 \qquad 0\leq t\leq T,
\end{equation}
where $L$ is the coordinate Lagrangian \eqref{eq:coordinate-Lagrangian}.
\end{lemma}

\begin{proof}
Along the reference horizontal path, the coefficient $\theta$ in \eqref{coef-theta} satisfies
\[
 \theta_i(t,\phi_t,z)=g_{ij}(t,z)\eta^j(t,z),
\]
by \eqref{eq:delta-definition}.
At the normal-coordinate center, \eqref{eq:metric-Taylor} and
\eqref{eq:Hara-drift-Taylor} give
\[
 \overline a(t,0)=g(t,0)=I_m,\qquad
 \nabla_zg(t,0)=0,\qquad
 \mathfrak h(t,0)=0.
\]
{Thus $\theta(t,\phi_t,0)=\eta(t,0)$, and the product rule gives}
\[
 {\begin{aligned}
 \overline a^{ki}(t,0)\partial_{z^k}\theta_i(t,\phi_t,0)
 &=\delta^{ki}\bigl[(\partial_{z^k}g_{ij})\eta^j
                    +g_{ij}\partial_{z^k}\eta^j\bigr](t,0)\\
 &=\delta^{ki}\delta_{ij}\partial_{z^k}\eta^j(t,0)
 =\Tr\nabla_z\eta(t,0).
 \end{aligned}}
\]
{In \eqref{eq:center-potential} the term
$\theta\cdot\mathfrak h$ vanishes at the center, and the quadratic term
reduces to $\frac12|\eta(t,0)|^2$.  Lemma~\ref{lem:trace-drift} and
orthonormality of the frame now give}
\begin{equation}\label{eq:centre-weight-geometric}
\begin{aligned}
 J(t,\phi_t,0)
 ={}&\frac12|\eta(t,0)|^2
  +\frac12\Tr \nabla_z\eta(t,0) \\
 ={}&\frac12|\mathfrak b(\phi_t,\psi_t)-\dot\psi_t|_{g_t}^2
     +\frac12\divv_{g_t}\mathfrak b(\phi_t,\psi_t)+\frac14\Tr_{g_t}\dot g_t(\psi_t)
     -\frac1{12}R_V(\phi_t,\psi_t).
\end{aligned}
\end{equation}
For fixed $y$, Jacobi's
determinant identity and $\rho(x,y)=\sqrt{\det g(x,y)}$ give
\begin{align*}
\partial_{x^k}\log\rho(x,y)=\frac12\partial_{x^k}\log\det g(x,y)=\frac12\Tr\left(g(x,y)^{-1}\partial_{x^k}g(x,y)\right).
\end{align*}
Using the definition of $\dot g_t$ in \eqref{eq:gt}, we therefore obtain
\begin{equation}\label{eq:volume-term-identification}
\begin{aligned}
 \frac14\Tr_{g_t}\dot g_t(\psi_t)
 &=\frac14\dot\phi_t^k
   \Tr\left(g(\phi_t,\psi_t)^{-1}
\partial_{x^k}g(\phi_t,\psi_t)\right)=\frac12\dot\phi_t^k
\partial_{x^k}\log\rho(\phi_t,\psi_t)\\
&=\frac12v(\phi_t,\psi_t)\cdot
   \nabla_x\log\rho(\phi_t,\psi_t).
\end{aligned}
\end{equation}
The last equality is precisely the admissibility condition
\eqref{eq:admissibility}.
{Here $\dot g_t(\psi_t)$ means that we evaluate
\eqref{eq:gt} at $y=\psi_t$ only after differentiation.  It is not the
total derivative of $g_t(\psi_t)$: the motion of the center is already
accounted for in \eqref{eq:delta-zero}.}
Substituting \eqref{eq:volume-term-identification} into
\eqref{eq:centre-weight-geometric} gives
\eqref{eq:centre-weight-identification}, by \eqref{eq:coordinate-Lagrangian}.
\end{proof}

\subsection{Completion of the proof}

We now combine the exact tube identity of
Lemma~\ref{prop:euclidean-tube-reduction}, the direct small-ball expansion of
Lemma~\ref{prop:exact-small-ball}, and the geometric identification of
the center weight with the coordinate Lagrangian in
Lemma~\ref{prop:centre-weight}.  The action formula
\eqref{eq:action-functional} then gives the path-dependent exponent.
For comparison, the corresponding assembly in the time-dependent
elliptic case appears in \cite[Section~3.2, pp.~116--119]{Coulibaly2014}.
Here the horizontal ODE is retained in the joint process throughout the
small-ball argument.

\begin{proof}[Proof of Theorem \ref{thm:main}]
Fix $(\phi,\psi)\in\cA$.
The tube identity \eqref{eq:intrinsic-Z-tube}, the expansion
\eqref{eq:exact-small-ball}, the identification
\eqref{eq:centre-weight-identification}, and \eqref{eq:action-functional} give
\[
 \Prob\bigl(\cT_\varepsilon(\psi)\bigr)
 =P_Z(\mathcal B_\varepsilon)
 =p_m(\varepsilon)
   \exp\left\{-\cS[\phi,\psi]+O_{\phi,\psi}(\varepsilon)\right\}.
\]
Equivalently, by the meaning of $O_{\phi,\psi}(\varepsilon)$, there are
$\varepsilon_{\phi,\psi}>0$, $C_{\phi,\psi}<\infty$, and a deterministic function
$R_{\phi,\psi}$ such that
\begin{equation}\label{eq:proof-preasymptotic}
 \Prob\bigl(\cT_\varepsilon(\psi)\bigr)
 =p_m(\varepsilon)
   \exp\left\{-\cS[\phi,\psi]+R_{\phi,\psi}(\varepsilon)\right\},
 \qquad
 |R_{\phi,\psi}(\varepsilon)|\leq C_{\phi,\psi}\varepsilon
\end{equation}
for $0<\varepsilon<\varepsilon_{\phi,\psi}$.

Since $|R_{\phi,\psi}(\varepsilon)|\leq C_{\phi,\psi}\varepsilon$,
\[
 |e^{R_{\phi,\psi}(\varepsilon)}-1|
 \leq e^{C_{\phi,\psi}\varepsilon}|R_{\phi,\psi}(\varepsilon)|
 =O_{\phi,\psi}(\varepsilon).
\]
Substitution into \eqref{eq:proof-preasymptotic} proves
\eqref{eq:main-asymptotic}.

\end{proof}

\section{Proof of the Lamperti-induced OM formula}
\label{sec:Lamperti-comparison}

{We prove Theorem~\ref{thm:Lamperti-OM} by applying
Theorem~\ref{thm:main} to the transformed system. We then express
the resulting energy and divergence in the original variables.
Remark~\ref{rem:Lamperti-independent} gives an independent
verification of the action.}
Define the Lamperti coordinate process and reference path by
\[
 U_t:=\Sigma(X_t,Y_t),\qquad \varphi_t:=\Sigma(\phi_t,\psi_t).
\]
We first verify the reduction to additive noise.

\begin{lemma}[Lamperti reduction]\label{Lamperti-red}
Under Assumption~\ref{ass:Lamperti-compatible}, the process $(X,U)$ solves
\begin{equation}\label{eq:Lamperti-additive-system}
\left\{
\begin{aligned}
 \dd X_t&=\alpha(X_t,U_t)\,\dd t,\\
 \dd U_t&=\beta(X_t,U_t)\,\dd t+\dd W_t,
\end{aligned}
\right.
\end{equation}
with initial point $(x_0,\Sigma(x_0,y_0))$ and coefficient fields
defined by \eqref{eq:Lamperti-coefficients}.
{This system satisfies Assumption~\ref{ass:smooth}
with vertical diffusion coefficient $I_m$.}
\end{lemma}

\begin{proof}
For each fixed $x$, the isometry underlying
\eqref{eq:Lamperti-flat-geometry} preserves the Laplace--Beltrami operator.  In
particular, for each Euclidean coordinate function $z^i$,
\[
 \Delta_V\Sigma^i(x,\cdot)
 =\bigl(\Delta_z z^i\bigr)\circ\Sigma(x,\cdot)=0,
 \qquad 1\leq i\leq m,
\]
where $\Delta_z=\sum_{j=1}^m\partial_{z^j}^2$.
This proves $\Delta_V\Sigma=0$ componentwise.
For fixed $x$, the intrinsic drift formula
\eqref{eq:intrinsic-drift-Christoffel} and the coordinate expression
for $\Delta_V$ in \eqref{eq:vertical-Laplacian} therefore give
\[
 (\nabla_y\Sigma)\,b
   +\frac12a^{ij}\partial_{y^i}\partial_{y^j}\Sigma
 =(\nabla_y\Sigma)\,\mathfrak b+\frac12\Delta_V\Sigma
 =\sigma^{-1}\mathfrak b.
\]
The process $X$ is absolutely continuous and hence has finite variation,
so $[X,X]=[X,Y]=0$.
Applying It\^o's formula componentwise and using the coordinate generator
\eqref{eq:generator-coordinate}, we obtain
\[
\begin{aligned}
 \dd\Sigma(X_t,Y_t)
 ={}&\left[(\nabla_x\Sigma)\,v+(\nabla_y\Sigma)\,b
   +\frac12a^{ij}\partial_{y^i}\partial_{y^j}\Sigma\right](X_t,Y_t)\,\dd t +[(\nabla_y\Sigma)\,\sigma](X_t,Y_t)\,\dd W_t\\
 ={}&\left[(\nabla_x\Sigma)\,v+\sigma^{-1}\mathfrak b\right](X_t,Y_t)
      \,\dd t+\dd W_t.
\end{aligned}
\]
Together with the unchanged equation for $X$, this proves
\eqref{eq:Lamperti-additive-system}.
{The smooth inverse of $(x,y)\mapsto(x,\Sigma(x,y))$
makes $\alpha$ and $\beta$ smooth on $\R^{d+m}$. Almost surely,
the original solution has compact range on $[0,T]$, and so does
its continuous image $(X,U)$. By local pathwise uniqueness this
image is the non-explosive strong solution of
\eqref{eq:Lamperti-additive-system} from the stated initial point.
Its vertical covariance is $I_m$.}
\end{proof}

\begin{lemma}[{Additive degenerate OM formula}]
\label{lem:unit-vertical-OM}
{Consider system 
\eqref{eq:Lamperti-additive-system} with smooth drifts $\alpha,\beta$
and a non-explosive solution on $[0,T]$ from a fixed initial point.
For each fixed smooth reference pair $(\phi,\varphi)$ starting at
that point and satisfying $\dot\phi_t=\alpha(\phi_t,\varphi_t)$,}
\begin{equation}\label{eq:unit-vertical-OM}
 {\begin{aligned}
 &\Prob(\norm{U-\varphi}_T<\varepsilon)\\
 &\quad=p_m(\varepsilon)
 \exp\left\{-\frac12\int_0^T
 \left[|\dot\varphi_t-\beta(\phi_t,\varphi_t)|^2
       +(\divv_z\beta)(\phi_t,\varphi_t)\right]\dd t\right\}
 [1+O_{\phi,\varphi}(\varepsilon)]
 \end{aligned}}
\end{equation}
{as $\varepsilon\downarrow0$.}
\end{lemma}

\begin{proof}
{The system satisfies Assumption~\ref{ass:smooth}.
In the vertical variable $z$ its metric is Euclidean, so
$g=I_m$, $\rho=1$, $R_V=0$, $\mathfrak b=\beta$ and
$\divv_V\mathfrak b=\divv_z\beta$. The current-metric tube is
exactly $\{\norm{U-\varphi}_T<\varepsilon\}$. Substitution into
\eqref{eq:coordinate-Lagrangian} and \eqref{eq:main-asymptotic}
gives \eqref{eq:unit-vertical-OM}.}
\end{proof}

\begin{lemma}[Lamperti divergence decomposition]
\label{lem:Lamperti-divergence}
Under Assumption~\ref{ass:Lamperti-compatible},
\begin{equation}\label{eq:Lamperti-divergence}
\begin{aligned}
 (\divv_z\beta)(x,\Sigma(x,y))={}&\divv_V\mathfrak b(x,y)+v(x,y)\cdot\nabla_x\log\rho(x,y)\\
&+\Tr\!\left(\nabla_x\Sigma(x,y)\nabla_yv(x,y)\sigma(x,y)\right).
\end{aligned}
\end{equation}
\end{lemma}

\begin{proof}
Fix $(x,y)$ and evaluate all coefficients below there.  Since
$\nabla_y\Sigma=\sigma^{-1}$, we have $\rho=|\det\sigma^{-1}|$.
Differentiating \eqref{eq:Lamperti-coefficients} with respect to $y$
and using the inverse Jacobian $\sigma$ gives
\[
 (\divv_z\beta)(x,\Sigma(x,y))
 =\sigma^j_i\partial_{y^j}
   \left(\partial_{x^k}\Sigma^i\,v^k
         +(\sigma^{-1})^i_l\mathfrak b^l\right).
\]
Here $i,j,l$ range from $1$ to $m$ and $k$ from $1$ to $d$.
For any horizontal or vertical coordinate $q$, Jacobi's determinant formula takes
the form
\begin{equation}\label{eq:Lamperti-Jacobi}
 \partial_q\log\rho
 =\partial_q\log|\det\sigma^{-1}|
 =\Tr\!\left(\sigma\,\partial_q\sigma^{-1}\right)
 =\sigma^j_i\partial_q(\sigma^{-1})^i_j.
\end{equation}
{By \eqref{eq:Lamperti-compatibility},
$\partial_{y^j}(\sigma^{-1})^i_l=\partial_{y^l}(\sigma^{-1})^i_j$.
Applying the product rule and then \eqref{eq:Lamperti-Jacobi} with
$q=y^l$ gives}
\[
 \sigma^j_i\partial_{y^j}
       \bigl((\sigma^{-1})^i_l\mathfrak b^l\bigr)
 =\partial_{y^l}\mathfrak b^l
   +\mathfrak b^l\sigma^j_i\partial_{y^l}(\sigma^{-1})^i_j
 =\divv_y\mathfrak b+\mathfrak b\cdot\nabla_y\log\rho
 =\divv_V\mathfrak b.
\]
For the horizontal contribution, commuting mixed derivatives and using
\eqref{eq:Lamperti-Jacobi} with $q=x^k$ gives
\[
\begin{aligned}
 \sigma^j_i\partial_{y^j}(\partial_{x^k}\Sigma^i\,v^k)
 &=v^k\sigma^j_i\partial_{x^k}(\sigma^{-1})^i_j
   +\sigma^j_i\partial_{x^k}\Sigma^i\partial_{y^j}v^k\\
 &=v\cdot\nabla_x\log\rho
   +\Tr(\nabla_x\Sigma\,\nabla_yv\,\sigma).
\end{aligned}
\]
Adding the two identities proves \eqref{eq:Lamperti-divergence}.
\end{proof}

\begin{proof}[Proof of Theorem~\ref{thm:Lamperti-OM}]
Fix $(\phi,\psi)\in\cA$ and use the process $U$ and reference path
$\varphi$ defined at the beginning of this section.
Then \eqref{eq:Lamperti-tube} becomes
\[
 \cT_\varepsilon^\Sigma(\phi,\psi)
 =\{\norm{U-\varphi}_T<\varepsilon\}.
\]
The transformed reference path satisfies
\begin{equation}\label{eq:Lamperti-reference-energy}
\begin{aligned}
 \dot\phi_t&=\alpha(\phi_t,\varphi_t),\\
 \dot \varphi_t
 &=\beta(\phi_t,\varphi_t)+\sigma(\phi_t,\psi_t)^{-1} \bigl(\dot\psi_t-\mathfrak b(\phi_t,\psi_t)\bigr).
\end{aligned}
\end{equation}
These identities follow by the ordinary chain rule, admissibility, and
\eqref{eq:Lamperti-coefficients}.  In particular, the transformed
reference pair is admissible for the additive system and has the same
initial point $(x_0,\Sigma(x_0,y_0))$ as $(X,U)$.
{By Lemma~\ref{Lamperti-red}, the transformed system
meets the hypotheses of Lemma~\ref{lem:unit-vertical-OM}.
We can thus apply \eqref{eq:unit-vertical-OM} to this reference pair.}
Since
$\sigma^{-\top}\sigma^{-1}=g$, \eqref{eq:Lamperti-reference-energy} gives
\[
 |\dot \varphi_t-\beta(\phi_t,\varphi_t)|^2
 =|\dot\psi_t-\mathfrak b(\phi_t,\psi_t)|_{g(\phi_t,\psi_t)}^2.
\]
{Substituting this identity and
\eqref{eq:Lamperti-divergence} into \eqref{eq:unit-vertical-OM}
gives \eqref{eq:Lamperti-OM-asymptotic}--\eqref{eq:Lamperti-action}.
Since $\varphi_t=\Sigma(\phi_t,\psi_t)$ for a fixed $\Sigma$,
the relative error $O_{\phi,\varphi}(\varepsilon)$ is
$O_{\phi,\psi}(\varepsilon)$ in the original variables.}
\end{proof}

\begin{remark}
\label{rem:Lamperti-independent}
{Under the boundedness assumptions of Aihara and Bagchi,
their Theorem~2 \cite[p.~1956, (7)--(8)]{AiharaBagchi1999}
yields the same action as in \eqref{eq:unit-vertical-OM}, with
$1+o(1)$ in place of $1+O_{\phi,\varphi}(\varepsilon)$.
Their small ball constrains only the noisy component in the
supremum norm, with the full initial state fixed.
To meet their boundedness hypotheses, multiply both
drifts by a smooth compactly supported cutoff equal to one on a
bounded neighborhood of the compact reference path $(\phi,\varphi)$.
The resulting drifts belong to $C_b^1$ and $C_b^2$, respectively.
For either system, let $L$ be a Lipschitz constant for $\alpha$ on
the closure of this neighborhood. On its tube event, up to the
first exit, admissibility and Gronwall's inequality give}
\[
 {|X_t-\phi_t|
 \leq L\int_0^t|X_s-\phi_s|\,\dd s+Lt\varepsilon
 \leq LT e^{LT}\varepsilon.}
\]
{Together with $|U_t-\varphi_t|<\varepsilon$,
this rules out exit for sufficiently small $\varepsilon$.
If we drive both systems with the same Brownian motion, pathwise
uniqueness up to the first exit implies that their tube events
coincide almost surely. The cutoff also leaves the drifts and their
derivatives unchanged along the reference path. Thus, by
\eqref{eq:Lamperti-reference-energy} and \eqref{eq:Lamperti-divergence},
the action in the formula of Aihara and Bagchi agrees with
\eqref{eq:Lamperti-action}.
The quantitative remainder in \eqref{eq:Lamperti-OM-asymptotic}
comes from Theorem~\ref{thm:main}.}
\end{remark}

\section*{Acknowledgements}
A.~Zhang gratefully acknowledges financial support from the China Scholarship Council
for a research visit to the Technical University of Munich. The work of Q.~Huang was supported by the National Natural Science Foundation of China
under Grant No.~12501241, the Basic Research Program of Jiangsu Province under Grant
No.~BK20251280, the Fundamental Research Funds for the Central Universities
under Grant No.~2242026RCB0008 (Zhishan Young Scholars), the Jiangsu Provincial Scientific Research
Center of Applied Mathematics under Grant No.~BK20233002, the Start-up
Research Fund of Southeast University under Grant No.~RF1028624194,
and
the Young Elite Scientists Sponsorship Program by JSAST.

\section*{Declarations}

\paragraph{Competing interests.}
The authors declare that they have no competing financial or non-financial
interests that could have influenced the work reported in this paper.

\paragraph{Data availability.}
The datasets generated and analyzed during the current study are
available from the corresponding author on reasonable request.

\paragraph{Declaration of generative AI and AI-assisted technologies in the manuscript preparation process.}
During manuscript preparation and revision, the authors used OpenAI Codex
{to assist with checking proofs, revising the exposition
and verifying cross-references.} After using this tool, the authors reviewed and edited the content as needed and take full responsibility for the content of the published article.

\paragraph{Author contributions.}
All authors contributed to the conceptualization, methodology, formal
analysis, and preparation of the manuscript.  All authors reviewed and
approved the final manuscript.

\appendix
\section{Auxiliary proofs}
\label{app:auxiliary-proofs}

\subsection{Proof of the conditional Hara estimate}
\label{app:Hara-estimate}

We use the reference system, stopping convention, and notation of
Lemma~\ref{lem:line-integral}, together with the global extensions from
Section~\ref{sec:euclidean-reduction}.

\begin{proof}[Proof of Lemma~\ref{lem:line-integral}]
\textit{(i)} The global extensions and their spatial derivatives are bounded, so
both reference systems have unique strong solutions before stopping.
Continuing the horizontal ODE after the vertical stopping time is
justified by Lemma~\ref{lem:horizontal-control}; let $C,M$ be the constants
from that lemma.  Since
$\norm{V}_T\leq\varepsilon$, that lemma gives, in the coupled case,
\begin{equation}\label{eq:exact-parameter}
 \norm{\gamma-\phi}_T\leq C\varepsilon<\delta.
\end{equation}
In the coupled case, the horizontal ODE gives
$|\dot\gamma_t|=|\overline v(t,\gamma_t,V_t)|\leq M$ on $[0,T]$.
For the frozen reference $\gamma=\phi$, \eqref{eq:exact-parameter} is
immediate and the same speed bound follows from
$\dot\phi_t=\overline v(t,\phi_t,0)$.  In either case, $\gamma$ is
adapted and absolutely continuous, and hence has finite variation.
Both reference processes remain in the closed inner cylinder, including
after the vertical stopping time.  Because the extended and local
coefficients agree there, \eqref{eq:reduction-gauss-identities} gives
\begin{equation}\label{eq:joint-Hara-Gauss}
 \overline a(t,\gamma_t,z)z=z,
 \qquad 0\leq t\leq T,\quad |z|<r,
 \quad\text{almost surely}.
\end{equation}

We now identify the radial process.  In components, this identity is
\begin{equation}\label{eq:Hara-radial-identity}
 \sum_{j=1}^m\overline a^{ij}(t,\gamma_t,z)z^j=z^i.
\end{equation}
Differentiate the $i$th identity with respect to $z^i$ and sum over $i$.
Using $\overline a^{ij}=\overline a^{ji}$ and
$\mathfrak h^j=\frac12\partial_{z^i}\overline a^{ji}$ gives
\begin{equation}\label{eq:Hara-trace-identity}
\begin{aligned}
 m&=\sum_{i,j=1}^m\partial_{z^i}
       \bigl(\overline a^{ij}(t,\gamma_t,z)z^j\bigr)\\
  &=\sum_{i,j=1}^m
       \bigl(\partial_{z^i}\overline a^{ij}(t,\gamma_t,z)\bigr)z^j
    +\sum_{i=1}^m\overline a^{ii}(t,\gamma_t,z)\\
  &=2z\cdot\mathfrak h(t,\gamma_t,z)+\Tr\overline a(t,\gamma_t,z).
\end{aligned}
\end{equation}
Multiplying \eqref{eq:Hara-radial-identity} by $z^i$ and summing also
yields
\begin{equation}\label{eq:Hara-quadratic-identity}
 z^{\top}\overline a(t,\gamma_t,z)z=|z|^2.
\end{equation}

Put $S_t:=|V_t|^2$ and define the stopped scalar local martingale
\[
 N_t=2\int_0^{t\wedge\tau_\varepsilon}
 V_s\cdot\overline\sigma_k(s,\gamma_s,V_s)\,\dd W_s^k,
\]
where $\overline\sigma_k$ denotes the $k$th column of $\overline\sigma$.
{Since $V$ is constant after $\tau_\varepsilon$,
It\^o's formula and \eqref{eq:Hara-trace-identity} give}
\begin{equation}\label{eq:Hara-S-equation}
 {\begin{aligned}
 S_t&=N_t+\int_0^{t\wedge\tau_\varepsilon}
   \bigl(2V_s\cdot\mathfrak h(s,\gamma_s,V_s)
       +\Tr\overline a(s,\gamma_s,V_s)\bigr)\,\dd s\\
    &=N_t+m(t\wedge\tau_\varepsilon).
 \end{aligned}}
\end{equation}
By \eqref{eq:Hara-quadratic-identity},
\begin{equation}
 [N]_t
 =4\int_0^{t\wedge\tau_\varepsilon}
 V_s^{\top}\overline a(s,\gamma_s,V_s)V_s\,\dd s
 =4\int_0^{t\wedge\tau_\varepsilon}S_s\,\dd s.       \label{eq:Hara-N-bracket}
\end{equation}
{To represent $N$ without dividing by zero, take
$u_s=\overline\sigma(s,\gamma_s,V_s)^\top V_s/|V_s|$ when
$s\leq\tau_\varepsilon$ and $V_s\neq0$, and take a fixed unit vector
otherwise.  This predictable process has unit norm by
\eqref{eq:Hara-quadratic-identity}.  Thus $B_t:=\int_0^t u_s\cdot\dd W_s$
is a one-dimensional Brownian motion by L\'evy's characterization, and}
\[
 N_t=2\int_0^{t\wedge\tau_\varepsilon}\sqrt{S_s}\,\dd B_s.
\]
{It follows from \eqref{eq:Hara-S-equation} that $S$
solves the equation}
\[
 \dd S_t=2\sqrt{S_t}\,\dd B_t+m\,\dd t,
 \qquad S_0=0,
\]
{up to its first hit of the level $\varepsilon^2$.
It\^o's formula for $|W_t|^2$ gives the same scalar equation in law.
By uniqueness in law for the squared Bessel equation
\cite[Chapter~XI, Section~1]{RevuzYor1999}, the two processes have
the same law when each is stopped at its own first hit of
$\varepsilon^2$.  Since a hit at $T$ also excludes strict survival,}
\begin{equation*}
 \Prob(\{\norm{V}_T<\varepsilon\})
 =\Prob(\tau_\varepsilon>T)
 {=\Prob(\{\norm{W}_T<\varepsilon\})}
 =p_m(\varepsilon)>0.
\end{equation*}
This is precisely the smooth Besselization calculation in
\cite[Section~3.2.2, pp.~318--319]{Capitaine2000}.
{Although the integrand defining $N$ can depend on
$\gamma$, the drift in \eqref{eq:Hara-S-equation} and the quadratic
variation in \eqref{eq:Hara-N-bracket} involve no explicit dependence
on $\gamma$. The two reference systems therefore have the same
stopped radial law. This does not assert independence of the radial
and horizontal processes.}

\textit{(ii)} We next estimate the one-form integral.  Define
\[
\begin{aligned}
 f(t,x,z)&=\int_0^1\alpha_i(t,x,sz)z^i\,\dd s,\\
 H_{ij}(t,x,z)&=\int_0^1s
  (\partial_{z^j}\alpha_i-\partial_{z^i}\alpha_j)
  (t,x,sz)\,\dd s.
\end{aligned}
\]
Then $H_{ij}=-H_{ji}$.  Moreover,
\begin{align*}
 \partial_{z^i}f(t,x,z)
 &=\int_0^1\left[
s\partial_{z^i}\alpha_j(t,x,sz)z^j
    +\alpha_i(t,x,sz)\right]\dd s,\\
 \alpha_i(t,x,z)
 &=\int_0^1\frac{\dd}{\dd s}  \bigl[s\alpha_i(t,x,sz)\bigr]\dd s=\int_0^1\left[\alpha_i(t,x,sz)+s\partial_{z^j}\alpha_i(t,x,sz)z^j\right]\dd s.
\end{align*}
Subtracting the first identity from the second proves
\begin{equation}\label{eq:Hara-one-form-decomposition}
 \alpha_i(t,x,z)
 =\partial_{z^i}f(t,x,z)+H_{ij}(t,x,z)z^j.
\end{equation}
{This is the radial homotopy formula for a one-form on
a ball; compare \cite[Lemma~2, p.~315]{Capitaine2000}.
The remainder $H(t,x,z)z$ is tangent to the sphere through $z\ne0$
because $z^\top H(t,x,z)z=0$.  It need not be divergence-free.}

Since $\gamma$ is absolutely continuous, $[\gamma^j,V^i]=0$ for
every $j,i$.  The Stratonovich chain rule applied to
$f(t,\gamma_t,V_t)$ therefore gives, on $\{\norm{V}_T<\varepsilon\}$,
\[
\begin{aligned}
\int_0^T\partial_{z^i}f(t,\gamma_t,V_t)\circ\dd V_t^i
 ={}&f(T,\gamma_T,V_T)-f(0,\gamma_0,0)\\
 &-\int_0^T\partial_tf(t,\gamma_t,V_t)\,\dd t
 -\int_0^T\nabla_xf(t,\gamma_t,V_t)\cdot\dot\gamma_t\,\dd t.
\end{aligned}
\]
Since $f(t,x,0)=0$ for every $(t,x)$, also
$\partial_tf(t,x,0)=0$ and $\nabla_xf(t,x,0)=0$.  The mean-value theorem and
the derivative bounds on the closed inner cylinder imply
\[
 |f(t,x,z)|+|\partial_tf(t,x,z)|+|\nabla_xf(t,x,z)|\leq C|z|.
\]
Hence, using $|V_t|<\varepsilon$ on $\{\norm{V}_T<\varepsilon\}$ and
the deterministic speed bound $|\dot\gamma_t|\leq M$,
\begin{equation}\label{eq:Hara-gradient-bound}
\begin{aligned}
 \left|\int_0^T\partial_{z^i}f(t,\gamma_t,V_t)
                    \circ\dd V_t^i\right|
 &\leq C\varepsilon+CT\varepsilon
   +\int_0^T|\nabla_xf(t,\gamma_t,V_t)|\,|\dot\gamma_t|\,\dd t\\
 &\leq C(1+T+MT)\varepsilon
 \quad\text{on }\{\norm{V}_T<\varepsilon\}.
\end{aligned}
\end{equation}

It remains to estimate the antisymmetric part of
\eqref{eq:Hara-one-form-decomposition}.  Define the stopped continuous
local martingale
\[
 M_t^\varepsilon=\int_0^{t\wedge\tau_\varepsilon}
 (H(s,\gamma_s,V_s)V_s)_i \overline\sigma^i_k(s,\gamma_s,V_s)\,\dd W_s^k.
\]
For $G_i(t,x,z):=H_{ij}(t,x,z)z^j$, {the} It\^o--Stratonovich conversion gives
\begin{align*}
 \int_0^TG_i(t,\gamma_t,V_t)\circ\dd V_t^i
 ={}&\int_0^TG_i(t,\gamma_t,V_t)\,\dd V_t^i
 +\frac12\int_0^T\dd[G_i(\cdot,\gamma,V),V^i]_t.
\end{align*}
Because $[\gamma,V]=0$, on $\{\norm{V}_T<\varepsilon\}$ we have
\[
 \dd[G_i(\cdot,\gamma,V),V^i]_t
 =\partial_{z^l}G_i(t,\gamma_t,V_t)
   \overline a^{l i}(t,\gamma_t,V_t)\,\dd t,
\]
and
\[
 \partial_{z^l}G_i
 =(\partial_{z^l}H_{ij})z^j+H_{il}.
\]
Substituting the SDE for $V$ therefore yields, on $\{\norm{V}_T<\varepsilon\}$,
\begin{align*}
 \int_0^T(H(t,\gamma_t,V_t)V_t)_i\circ\dd V_t^i
 ={}&M_T^\varepsilon
 +\int_0^T(H(t,\gamma_t,V_t)V_t)_i
      \mathfrak h^i(t,\gamma_t,V_t)\,\dd t\\
 &+\frac12\int_0^T \overline a^{l i}(t,\gamma_t,V_t)
 \bigl[(\partial_{z^l}H_{ij})(t,\gamma_t,V_t)V_t^j
       +H_{il}(t,\gamma_t,V_t)\bigr]\,\dd t.
\end{align*}
The symmetry of $\overline a$ and antisymmetry of $H$ give
\[
 \overline a^{l i}H_{il}
 =\frac12\overline a^{l i}(H_{il}+H_{l i})=0.
\]
Every other finite-variation term in the preceding display contains the
factor $V_t$.  Hence the coefficient bounds give
\[
 \left|
 \int_0^T(H(t,\gamma_t,V_t)V_t)_i\circ\dd V_t^i
 -M_T^\varepsilon\right|
 \leq CT\varepsilon
 \quad\text{on }\{\norm{V}_T<\varepsilon\}.
\]
{Combining this estimate with
\eqref{eq:Hara-one-form-decomposition} and \eqref{eq:Hara-gradient-bound},
we obtain, after enlarging $C_1$ if necessary,}
\begin{equation}\label{eq:Hara-angular-reduction}
 \int_0^T\alpha_i(t,\gamma_t,V_t)\circ\dd V_t^i
 =M_T^\varepsilon+R_\varepsilon,
 \qquad |R_\varepsilon|\leq C_1\varepsilon,
 \quad\text{on }\{\norm{V}_T<\varepsilon\}{.}
\end{equation}
{The bound on $R_\varepsilon$ is pathwise on the survival
event.  Since $M^\varepsilon$ and $N$ are stopped, the following
estimates hold almost surely without conditioning:}
\begin{align}
 [M^\varepsilon]_T
 &=\int_0^{T\wedge\tau_\varepsilon}
 (H V)^{\top}\overline a(H V)\,\dd t
 \leq C_2\varepsilon^2,                              \label{eq:Hara-M-bracket}\\
 \dd[M^\varepsilon,N]_t
 &=2(H(t,\gamma_t,V_t)V_t)^{\top}\overline a(t,\gamma_t,V_t)V_t\,
   \mathbf1_{\{t<\tau_\varepsilon\}}\dd t\notag\\
 &=2(H(t,\gamma_t,V_t)V_t)\cdot V_t\,
   \mathbf1_{\{t<\tau_\varepsilon\}}\dd t=0{;}  \label{eq:Hara-orthogonality}
\end{align}
{here we used the bounds on $H$ and $\overline a$ in
\eqref{eq:Hara-M-bracket}, absorbing $T$ into $C_2$, and the identities
$\overline a V=V$ and $V^{\top}HV=0$ in \eqref{eq:Hara-orthogonality}.}

{For each $c\in\R$, the quadratic variation bound
\eqref{eq:Hara-M-bracket} implies Novikov's condition.  Hence the process}
\[
 {\mathcal E(cM^\varepsilon)_t
 :=\exp\left\{cM_t^\varepsilon
       -\frac{c^2}{2}[M^\varepsilon]_t\right\},\qquad 0\leq t\leq T,}
\]
{is a true martingale with initial value one.  Its terminal
value therefore has expectation one, and we may define}
$\dd\Prob_c=\mathcal E(cM^\varepsilon)_T\,\dd\Prob$.
Girsanov's theorem and \eqref{eq:Hara-orthogonality} show that
\[
 N-c[N,M^\varepsilon]=N
\]
is still a local martingale under $\Prob_c$, while its quadratic
variation remains the pathwise quantity \eqref{eq:Hara-N-bracket}.
{Thus both the drift and the quadratic variation of $S$
up to $\tau_\varepsilon$ are unchanged.  By the same uniqueness
argument as in part~\textup{(i)}, the stopped squared radius has the
same law under $\Prob_c$ and $\Prob$.  In particular,}
\[
 \Prob_c(\{\norm{V}_T<\varepsilon\})=\Prob(\{\norm{V}_T<\varepsilon\}).
\]
Compare the orthogonal-martingale argument in
\cite[Lemma~3, pp.~315--316]{Capitaine2000}.  Therefore
\[
 \E[\mathcal E(cM^\varepsilon)_T\mid \{\norm{V}_T<\varepsilon\}]
 =\frac{\E[\mathbf1_{\{\norm{V}_T<\varepsilon\}} \mathcal E(cM^\varepsilon)_T]}
{\Prob(\{\norm{V}_T<\varepsilon\})}=\frac{\Prob_c(\{\norm{V}_T<\varepsilon\})} {\Prob(\{\norm{V}_T<\varepsilon\})}=1.
\]
Since
\[
 e^{cM_T^\varepsilon}
 =\mathcal E(cM^\varepsilon)_T
  \exp\left\{\frac{c^2}{2}
[M^\varepsilon]_T\right\},
\]
{the quadratic variation bound \eqref{eq:Hara-M-bracket} implies}
\[
 1\leq\E[e^{cM_T^\varepsilon}\mid \{\norm{V}_T<\varepsilon\}]
 \leq e^{c^2C_2\varepsilon^2/2}.
\]
Combining this with \eqref{eq:Hara-angular-reduction} gives
\[
 e^{-|c|C_1\varepsilon}
 \leq
 \E\left[e^{c\int_0^T\alpha_i(t,\gamma_t,V_t)\circ\dd V_t^i}
          \mid \{\norm{V}_T<\varepsilon\}\right]
 \leq e^{|c|C_1\varepsilon+c^2C_2\varepsilon^2/2},
\]
which proves \eqref{eq:Hara-conditional}.
\end{proof}


\subsection{Proof of the uniform normal-coordinate expansion}
\label{app:normal-jets}

We retain the notation of Subsection~\ref{subsec:geometric-identification}, in particular
$g_t$, $\Psi_t$, $e_i(t)$, and $\eta$ from
\eqref{eq:base-fiber-metric} and \eqref{eq:delta-definition}.

\begin{proof}[Proof of Lemma~\ref{lem:normal-Taylor}]
For each fixed $t$, the map $\Psi_t$ is the exponential map at $\psi_t$
written in the orthonormal frame $e_i(t)$.  The standard Taylor formula in
Riemannian normal coordinates gives \eqref{eq:metric-Taylor}; see
\cite[Section~3.3, p.~320]{Capitaine2000} and
\cite[Section~3, p.~115]{Coulibaly2014}.  Since the quadratic part of
$g_{ij}-\delta_{ij}$ has order two, the identity
$\overline a^{ik}g_{kj}=\delta^i_j$ gives \eqref{eq:inverse-metric-Taylor}.

For completeness, let $E_{ij}=g_{ij}-\delta_{ij}$.  Then
$E=O(|z|^2)$, and
\[
 \det(I+E)=1+\Tr E+O(|z|^4),\qquad
 \sqrt{\det(I+E)}=1+\frac12\Tr E+O(|z|^4).
\]
The $O(|z|^3)$ remainder in \eqref{eq:metric-Taylor} contributes an
$O(|z|^3)$ term to the last display.  Moreover,
\[
 \Tr E
 =-\frac13\delta^{ij}R_{ikjl}(t)z^kz^l+O(|z|^3)
 =-\frac13\Ric_{kl}(t)z^kz^l+O(|z|^3).
\]
This proves \eqref{eq:volume-Taylor}.

Differentiating \eqref{eq:inverse-metric-Taylor} and summing over $j$
yields
\[
 \partial_{z^j}\overline a^{ij}(t,z)
 =\frac13\left(
   R^i{}_{j}{}^j{}_{l}(t)z^l
   +R^i{}_{k}{}^j{}_{j}(t)z^k\right)+O(|z|^2)
 =-\frac13\Ric^i{}_l(t)z^l+O(|z|^2).
\]
Here $R^i{}_{k}{}^j{}_{j}=0$ by antisymmetry in the last two indices,
whereas $R^i{}_{j}{}^j{}_{l}=-\Ric^i{}_{l}$ with the convention
fixed in Section~\ref{subsec:moving-normal-coordinates}.
Equation \eqref{eq:Hara-drift-Taylor} follows from
\eqref{eq:Hara-drift}.  Finally, all data vary smoothly with $t$, and
$[0,T]$ is compact.  Taylor's theorem with parameter therefore makes all
remainders, including their first $z$-derivatives, uniform in $t$.
\end{proof}

\subsection{Proof of the center drift identities}
\label{app:drift-jets}

\begin{proof}[Proof of Lemma~\ref{lem:trace-drift}]
For $y=\Psi_t(z)$, define the velocity of the moving chart, with $y$
held fixed, by
\[
 \xi^i(t,z)
 :=\partial_t\Theta^i(t,\phi_t,y)
   +\partial_{x^j}\Theta^i(t,\phi_t,y)\dot\phi_t^j.
\]
Write $\mathfrak b^i(t,z)$ for the components of $\mathfrak b(\phi_t,\cdot)$ in the
coordinates $z$, let $\Gamma^i_{jk}(t,z)$ be the Christoffel symbols of
$g_{ij}(t,z)$, and put
\[
 c^i(t,z):=-\frac12\overline a^{jk}(t,z)\Gamma^i_{jk}(t,z).
\]
We first decompose the restricted drift exactly.  On the inner cylinder the
extended coefficients equal the local fields in
\eqref{eq:reduction-coefficients}.  Evaluating those formulas at
$x=\phi_t$ and $y=\Psi_t(z)$ gives
\begin{align*}
 \overline b^k(t,z)
 ={}&\partial_t\Theta^k
   +\partial_{x^l}\Theta^k v^l(\phi_t,y)
   +\partial_{y^i}\Theta^k b^i(\phi_t,y)
   +\frac12a^{ij}(\phi_t,y)
                 \partial_{y^i}\partial_{y^j}\Theta^k\\
 ={}&\xi^k(t,z)
   +\partial_{x^l}\Theta^k
      \bigl[v^l(\phi_t,y)-\dot\phi_t^l\bigr]
   +\left(\frac12\Delta_{g_t}
          +\mathfrak b(\phi_t,\cdot)\cdot\nabla_y\right)\Theta^k(y),
\end{align*}
where $\Delta_{g_t}$ denotes the {Laplace--Beltrami operator of $g_t$}.
All derivatives of $\Theta$ in this display are evaluated at $(t,\phi_t,y)$.
In the second equality we used \eqref{eq:generator-geometric}.  Since
$\Theta^i(y)=z^i$ in this chart,
\[
 \Delta_{g_t}z^i=-\overline a^{jk}(t,z)\Gamma^i_{jk}(t,z),
 \qquad
 \mathfrak b(\phi_t,\cdot)\Theta^i=\mathfrak b^i(t,z).
\]
Admissibility gives $\dot\phi_t=v(\phi_t,\psi_t)$; hence
\begin{equation}\label{eq:drift-decomposition}
 \overline b(t,z)=\xi(t,z)+\mathfrak b(t,z)+c(t,z)+h(t,z),
\end{equation}
where
\begin{equation*}
 h^i(t,z)
=\partial_{x^j}\Theta^i(t,\phi_t,\Psi_t(z))
   \bigl[
    v^j(\phi_t,\Psi_t(z))-v^j(\phi_t,\psi_t)
   \bigr].
\end{equation*}

Since $\Theta(t,x,\psi_t)=0$ for every nearby $x$,
\[
 \nabla_x\Theta(t,\phi_t,\psi_t)=0.
\]
The smooth inverse chart satisfies
$|\Psi_t(z)-\psi_t|\leq C|z|$.  The mean-value theorem therefore gives
\[
 |\nabla_x\Theta(t,\phi_t,\Psi_t(z))|\leq C|z|,
 \qquad
 |v(\phi_t,\Psi_t(z))-v(\phi_t,\psi_t)|\leq C|z|.
\]
Consequently,
\begin{equation}\label{eq:drift-remainder-order}
 h(t,z)=O(|z|^2),\qquad h(t,0)=0,\qquad \nabla_zh(t,0)=0.
\end{equation}

We next compute $\xi(t,0)$ and $\nabla_z\xi(t,0)$.  Differentiating
$\Theta(t,\phi_t,\Psi_t(z))=z$ with respect to $t$, while $z$ is fixed,
gives
\begin{equation}\label{eq:moving-chart-identity}
 \xi(t,z)
 +\nabla_y\Theta(t,\phi_t,\Psi_t(z))\partial_t\Psi_t(z)=0.
\end{equation}
{Differentiating the same inverse identity with respect
to $z^j$ at $z=0$ gives
$\nabla_y\Theta^i(t,\phi_t,\psi_t)e_j(t)=\delta^i_j$.
Since the frame is $g_t(\psi_t)$-orthonormal, its dual satisfies}
\[
 {\nabla_y\Theta^i(t,\phi_t,\psi_t)u
 =g_t(u,e_i(t)),\qquad u\in T_{\psi_t}\R^m.}
\]
{As $\Psi_t(0)=\psi_t$, \eqref{eq:moving-chart-identity} yields}
\[
 {\xi^i(t,0)=-g_t(\dot\psi_t,e_i(t)).}
\]
Let $D^t/\dd t$ denote covariant differentiation along $\psi_t$ for the
Levi--Civita connection of $g_t$; in the fixed vertical coordinates,
\[
 \left(\frac{D^t e_l}{\dd t}\right)^i
 :=\frac{\dd e_l^i}{\dd t}
   +\Gamma^i_{jk}(\phi_t,\psi_t)
     \dot\psi_t^j e_l^k.
\]
Differentiating \eqref{eq:moving-chart-identity} with respect to $z^j$
and then setting $z=0$ gives
\begin{equation}\label{eq:moving-chart-derivative-raw}
 \partial_{z^j}\xi^i(t,0)
 =-\nabla_y^2\Theta^i(t,\phi_t,\psi_t)[e_j(t),\dot\psi_t]
  -\nabla_y\Theta^i(t,\phi_t,\psi_t)\dot e_j(t).
\end{equation}
The covariant Hessian of each normal-coordinate function vanishes at the
center, because $\Gamma^i_{jk}(t,0) = 0$.  In the fixed vertical coordinates
this says, for $u,w\in T_{\psi_t}\R^m$,
\[
 \nabla_y^2\Theta^i(t,\phi_t,\psi_t)[u,w]
 =\nabla_y\Theta^i(t,\phi_t,\psi_t)
   \bigl(\Gamma^{g_t}(u,w)\bigr).
\]
Here
$\Gamma^{g_t}(u,w)^i
 =\Gamma^i_{jk}(\phi_t,\psi_t)u^j w^k$
is the Christoffel bilinear term in the fixed vertical coordinates.
Taking $(u,w)=(e_j,\dot\psi_t)$ and using the symmetry of the
Levi--Civita Christoffel symbols, substitution into
\eqref{eq:moving-chart-derivative-raw} yields
\begin{equation}\label{eq:moving-chart-derivative}
 \partial_{z^j}\xi^i(t,0)
 =-g_t\left(\frac{D^t e_j}{\dd t},e_i(t)\right).
\end{equation}
This moving-normal-coordinate calculation is also used in
\cite[Section~2, Lemmas~1--2 and Proposition~2, pp.~109--111]{Coulibaly2014}.

Since $g_t(\psi_t)(e_i(t),e_j(t))=\delta_{ij}$, metric compatibility gives
\[
 0=\frac{\dd}{\dd t}g_t(\psi_t)(e_i,e_j)
  =\dot g_t(\psi_t)(e_i,e_j)
   +g_t\left(\frac{D^t e_i}{\dd t},e_j\right)
   +g_t\left(e_i,\frac{D^t e_j}{\dd t}\right).
\]
Putting $i=j$, summing over $i$, and using
\eqref{eq:moving-chart-derivative}, we obtain
\begin{equation}\label{eq:moving-chart-trace}
 \Tr \nabla_z\xi(t,0)
 =\frac12\Tr_{g_t}\dot g_t(\psi_t).
\end{equation}

{To compute $c-\mathfrak h$, fix $t$ and use the coordinates
$z$, in which $g=g(t,z)$ is the matrix of $\Psi_t^*g_t$ and
$g^{-1}=\overline a(t,z)$.  Apply \eqref{eq:vertical-Laplacian} and
$\Delta_{g_t}=\divv_{g_t}\nabla_{g_t}$ to the coordinate function
$z^i$.  Its second partial derivatives vanish, and its metric gradient
has components $\overline a^{ji}$.  Thus}
\[
 {\begin{aligned}
 2c^i=-\overline a^{jk}\Gamma^i_{jk}
 &=\Delta_{g_t}z^i
 =\frac1{\sqrt{\det g}}\,\partial_{z^j}
    \bigl(\sqrt{\det g}\,\overline a^{ji}\bigr)\\
 &=\partial_{z^j}\overline a^{ji}
   +\overline a^{ji}\partial_{z^j}\log\sqrt{\det g}.
 \end{aligned}}
\]
{By symmetry and \eqref{eq:Hara-drift}, the first term
on the last line is $2\mathfrak h^i$.  Hence}
\begin{equation*}
 c^i-\mathfrak h^i
 =\frac12\overline a^{ij}\partial_{z^j}
   \log\sqrt{\det g}.
\end{equation*}
By \eqref{eq:volume-Taylor},
\[
 \log\sqrt{\det g(t,z)}
 =-\frac16\Ric_{kl}(t)z^kz^l+O(|z|^3),
\]
and hence, using $\overline a^{ij}(t,z)=\delta^{ij}+O(|z|^2)$,
\[
 (c-\mathfrak h)^i(t,z)
 =-\frac16\Ric^i{}_l(t)z^l+O(|z|^2),
\]
and therefore
\begin{equation}\label{eq:curvature-trace}
 \Tr \nabla_z(c-\mathfrak h)(t,0)=-\frac16R_V(\phi_t,\psi_t).
\end{equation}
Finally, the coordinate divergence formula gives
\[
 \divv_{g_t}\mathfrak b(\phi_t,\psi_t)
 =\frac1{\sqrt{\det g}}\,
   \partial_{z^i}\bigl(\sqrt{\det g}\,\mathfrak b^i\bigr)
  \Big|_{z=0}
 =\partial_{z^i}\mathfrak b^i(t,0),
\]
because $g_{ij}(t,0)=\delta_{ij}$ and
$\partial_{z^k}g_{ij}(t,0)=0$.  The vanishing of the Christoffel symbols
at the center and \eqref{eq:Hara-drift-Taylor} also give
\[
 c(t,0)=\mathfrak h(t,0)=0,\qquad
 \mathfrak b^i(t,0)=g_t(\mathfrak b(\phi_t,\psi_t),e_i(t)).
\]
It follows from \eqref{eq:drift-decomposition} and
\eqref{eq:drift-remainder-order} that
\begin{align*}
 \eta^i(t,0)
 &=\xi^i(t,0)+\mathfrak b^i(t,0),\\
 \Tr \nabla_z\eta(t,0)
 &=\Tr \nabla_z\xi(t,0)
   +\partial_{z^i}\mathfrak b^i(t,0)
   +\Tr \nabla_z(c-\mathfrak h)(t,0).
\end{align*}
Substituting \eqref{eq:moving-chart-trace} and
\eqref{eq:curvature-trace} gives
\begin{align*}
 \eta^i(t,0)
 &=g_t(\mathfrak b(\phi_t,\psi_t)-\dot\psi_t,e_i(t)),\\
 \Tr \nabla_z\eta(t,0)
 &=\divv_{g_t}\mathfrak b(\phi_t,\psi_t)
   +\frac12\Tr_{g_t}\dot g_t(\psi_t)
   -\frac16R_V(\phi_t,\psi_t).
\end{align*}
This proves \eqref{eq:delta-zero}--\eqref{eq:delta-trace}.
\end{proof}

\end{document}